\documentclass[11pt,a4paper]{article}
\usepackage[margin=1in]{geometry}
\usepackage{amsmath,amssymb,amsthm,mathtools,mathrsfs,bm}
\usepackage{graphicx,booktabs,array,tabularx,enumitem,needspace}
\usepackage{microtype}
\usepackage{xurl}
\usepackage[bookmarksnumbered,breaklinks]{hyperref}
\hypersetup{
	pdftitle={Global Convergence of the Randomly Initialized Generalized Power Method for O(3) Synchronization under GOE Noise},
	pdfsubject={Orthogonal group synchronization and nonconvex optimization},
	pdfkeywords={orthogonal group synchronization, generalized power method, random initialization, conditional Gaussian distribution, semidefinite programming (SDP)},
	pdfborder={0 0 0.65},linkbordercolor={1 0 0},
	citebordercolor={0 1 0},urlbordercolor={0 0.7 0.8}
}
\usepackage{bookmark}
\input{glyphtounicode}
\newtheorem{theorem}{Theorem}

\newtheorem{lemma}{Lemma}[section]
\newtheorem{proposition}[lemma]{Proposition}
\theoremstyle{definition}
\newtheorem{definition}[lemma]{Definition}
\newtheorem{remark}[lemma]{Remark}
\newcounter{algorithm}
\renewenvironment{proof}[1][\proofname]{%
	\par\pushQED{\qed}\normalfont\topsep6pt plus 2pt minus 2pt\relax
	\trivlist\item[\hskip\labelsep\textbf{#1:}]\ignorespaces
}{\popQED\endtrivlist}
\newcommand{\proofref}[3]{\par\nobreak\noindent
	The proof of #1~\ref{#2} is given in Appendix~\ref{#3}.\par}
\numberwithin{equation}{section}
\newcommand{\scaleD}{D_{\!*}}
\newcommand{\sinc}{\operatorname{sinc}}
\allowdisplaybreaks[2]
\title{\bfseries Global Convergence of the Randomly Initialized\\
	Generalized Power Method for \boldmath $O(3)$\\
	Synchronization under GOE Noise}
\author{Wenzhao Zhang\thanks{School of Mathematical Sciences, Beihang University, Beijing 100191, China.}  
  \and Chunfeng Cui\thanks{School of Mathematical Sciences, Beihang University, Beijing 100191, China.}
}
\date{December 25, 2026}

\begin{document}
	\maketitle
	
	\begin{abstract}
		
		Orthogonal group synchronization aims to recover a collection of orthogonal matrices from noisy measurements of their pairwise relative transformations. This problem arises in a variety of applications, including computer vision, robotics, and cryo-electron microscopy. A common approach is least-squares estimation, which leads to a nonconvex optimization problem. The generalized power method (GPM) has emerged as an effective algorithm for solving this problem. Existing convergence guarantees typically rely on spectral initialization, although numerical experiments suggest that the GPM can also succeed from a random start. In this work, we establish the global convergence of the GPM from random initialization for synchronization over $O(3)$. The $n$ initial matrices are independent Haar draws from $O(3)$, and the initialization is independent of the observations. The noise matrix is $\sigma_n W$, where $W$ is drawn from the unnormalized Gaussian orthogonal ensemble (GOE). We prove that there exists an absolute constant $C_*>0$ such that, whenever $0\leq \sigma_n\leq \sqrt{n}\exp(-C_*\sqrt{\log n})$, the following conclusions hold simultaneously with probability $1-O(e^{-2\sqrt{\log n}})$ as $n\to\infty$. 
		Within $\lceil\sqrt{\log n}\rceil+2$ iterations, the GPM enters a contraction neighborhood of a globally optimal orbit. Each subsequent iteration reduces the distance to the orbit by at least half, and the iterates converge to a single global minimizer. For $O(3)$ synchronization under GOE noise, this result explains why the GPM can succeed without spectral initialization, answering a question raised in [S.~Ling, \emph{SIAM J. Optim.}, 32 (2022), pp.~1018--1048].

	\end{abstract}
	
	\section{Introduction}\label{sec:intro}
	
	We study orthogonal group synchronization in three dimensions. The goal is to estimate a collection of orthogonal matrices $Z_1,\ldots,Z_n\in O(3)$ from noisy measurements of their pairwise relative transformations,
	\[
	A_{ij}=Z_iZ_j^\top+\sigma W_{ij},\qquad 1\le i<j\le n,
	\]
	where $\sigma\ge0$ is the noise level and the $W_{ij}$ are independent standard Gaussian matrices. Much of the interest in synchronization stems from applications in which relative orientations are easier to estimate than absolute ones. In molecular reconstruction~\cite{CSC12} and sensor network localization~\cite{CLS12}, for example, shared points allow one to estimate the relative orientations of overlapping local reconstructions. Synchronization then aligns the reconstructions in a common coordinate frame. Related problems arise in estimating camera orientations in structure from motion~\cite{SL20}, viewing directions in cryo-electron microscopy~\cite{SS12}, and robot poses in simultaneous localization and mapping~\cite{Rosen19}.
	
	A variety of approaches have been developed for group synchronization, including spectral methods, SDP, and nonconvex iterative methods. A prominent example of the latter is the generalized power method (GPM), which combines a simple update rule with theoretical guarantees of convergence and global optimality under suitable noise conditions. In recent years, the GPM has attracted increasing attention in the synchronization literature. In both phase synchronization~\cite{Boumal16,ZB18} and orthogonal group synchronization~\cite{LYS23,Ling22}, proofs of global convergence typically rely on a preliminary spectral step. Yet numerical experiments show that the GPM often converges with a certified small optimality gap even when we omit this step and draw the initial matrices independently from the uniform (Haar) distribution on $O(3)$. Therefore, this paper studies the convergence and global optimality theory of the GPM under random initialization.
	
	\Needspace{7\baselineskip}
	\subsection{Related work}
	
	To estimate the unknown group elements, spectral methods can already be nearly accurate~\cite{Singer11,BSS13}. In orthogonal group synchronization with Gaussian noise and randomly missing observations, a spectrally initialized polar iteration attains the minimax estimation error to leading order~\cite{GZ23}. Under the same asymptotic conditions, the spectral estimate alone achieves the same leading constant~\cite{Zhang24}. 
	
	Statistical optimality, however, does not guarantee that an estimate minimizes the least-squares loss for a given data set. Under Gaussian noise, minimizing this loss amounts to maximum likelihood estimation. 
		\space A lower bound on the minimum loss can be obtained from an SDP~\cite{Singer11}. This SDP is tight at low noise levels for both phase synchronization~\cite{BBS17} and orthogonal group synchronization~\cite{Ling23}. Under additive Gaussian noise in fixed dimension, tightness holds with high probability for $\sigma\le c\sqrt{n/\log n}$ with $c>0$ sufficiently small~\cite{ZB18,Ling22}. For low-rank factorizations of the SDP, every second-order critical point is globally optimal under suitable conditions on the rank and noise level~\cite{Ling23,MB24,LingGeom,Ling26}. In the analysis of the GPM, the lower bound serves as a certificate of global optimality.
		
		Convergence analysis is a key aspect of the analysis of the GPM, which is to show that the iterates converge to a point that attains the bound. Spectral initialization is a common technique combine with local convergence analysis to endow the GPM with favorable global convergence properties. For phase synchronization, Boumal~\cite{Boumal16} proved convergence from a spectral estimate to a global optimum at sufficiently low noise levels. Subsequent work established a linear rate~\cite{LYS17} and extended the guarantee to a near-optimal noise regime~\cite{ZB18}.For complete observations with Gaussian noise, Ling~\cite[Theorems~3.1 and~3.2]{Ling22} showed how the spectral estimate and the SDP certificate work together. The spectral estimate places the GPM in a region of linear convergence, and the certificate establishes that the limit is globally optimal. For fixed matrix dimension, this guarantee holds for noise levels up to order $\sqrt{n/\log n}$.

		Without spectral initialization, a local contraction argument alone cannot explain how the iterates reach the region where it applies. However, empirical evidence suggests that the GPM can converge 
		to a global optimum even from a random initialization~\cite{Ling22,LingGeom}. For closed subgroups of the orthogonal group, Liu, Yue, and So~\cite{LYS23} quantified how the initial error affects the accuracy of the iterates and explored its effect numerically by replacing true rotations with random ones. 
		
		The growth of weak initial correlations under random initialization has also been studied theoretically in several related problems. As observed for approximate message passing (AMP), taking a large-system limit at a fixed iteration can obscure the growth of such a small correlation~\cite{Perry18}. Tracking it over a growing number of iterations has proved effective for AMP in binary synchronization~\cite{LFW23} and for gradient descent and reshaped Wirtinger flow in phase retrieval~\cite{CCFM19,LPXH}.

		\Needspace{5\baselineskip}
		Motivated by these results, we ask the following question for $O(3)$ synchronization.
		
		\begin{quote}
			\itshape
			Under a suitable noise bound, does GPM converge with high probability to a global least-squares solution from independent Haar initialization?
		\end{quote}
		
		\Needspace{10\baselineskip}
		\subsection{Main contributions}
		
		We answer this question affirmatively for complete observations with additive noise $\sigma_n W$, where $W$ is drawn from the unnormalized Gaussian orthogonal ensemble (GOE). We prove that there exists an absolute constant $C_*>0$ such that, whenever
		\[
		0\le \sigma_n\le \sqrt n\,\exp(-C_*\sqrt{\log n}),
		\]
	
		the following holds with high probability. From independent Haar initialization, the GPM enters a contraction neighborhood of a globally optimal orbit within $\lceil\sqrt{\log n}\rceil+2$ iterations. The distance to this orbit then decreases by at least half at each step, and the iterates converge to a single global minimizer. Our local convergence analysis and optimality certificate build on the work of Ling~\cite{Ling22}.

		Our main technical contribution is a one-step comparison that quantifies how the GPM amplifies weak initial correlations. We measure alignment by the \emph{overlap matrix}, the average of the relative transformations between the true and estimated frames. Drawing on Gaussian conditioning in AMP analysis~\cite{BM11,JM13}, we construct a single-node reference process that omits the signal term but retains the dependence across iterations. We add the current signal to the reference input only when predicting the next overlap matrix. The signal cancels in the difference between the actual and reference inputs but retains its first-order effect on the mean projection. Since projection onto $O(3)$ is not globally Lipschitz, we establish a weighted bound on the expected projection error. The bound allows the input and perturbation to be correlated when they are jointly Gaussian conditional on the information available before the current Gaussian draw. We can thus control the one-step prediction error separately from the accumulated trajectory error and track the smallest singular value of the rescaled overlap matrix until one more GPM step suffices to enter the contraction neighborhood.
		
		The remainder of this manuscript is organized as follows.
		Section~\ref{sec:main} states the problem and main result. Sections~\ref{sec:predict} and~\ref{sec:growth} derive the one-step prediction and analyze signal growth, respectively. Section~\ref{sec:local} completes the proof by establishing local convergence and global optimality. Section~\ref{sec:experiments} compares the two initializations numerically. Section~\ref{sec:conclusion} summarizes the results and discusses open questions.
		
		\subsection*{Notation}
		We use standard notation from linear algebra. We write $I_d$ for the $d\times d$ identity matrix (omitting $d$ when clear), $B^\top$ for the transpose of $B$, and $\operatorname{tr}B$ for its trace when $B$ is square. For symmetric $B$, the relations $B\succeq0$ and $B\succ0$ denote positive semidefiniteness and positive definiteness, respectively. For real matrices $B,D$ of the same size, the Frobenius inner product and norm are
		\[
		\langle B,D\rangle_F=\operatorname{tr}(B^\top D),\qquad
		\|B\|_F=\langle B,B\rangle_F^{1/2}.
		\]
		We use $\|\cdot\|$ for the Frobenius norm of a matrix or the Euclidean norm of a vector. We order the singular values $s_j(B)$ from largest to smallest and denote the smallest by $s_{\min}(B)$. The spectral and nuclear norms are $\|B\|_{\rm op}=s_1(B)$ and $\|B\|_*=\sum_j s_j(B)$.
		
		For $X\in\mathbb R^{3n\times3}$, $X_i$ denotes the three rows at node $i$. For $A\in\mathbb R^{3n\times3n}$, $A_{ij}$ is its $(i,j)$th $3\times3$ block and $A_{i:}$ its $i$th block row. We write $\mathbb P$ and $\mathbb E$ for probability and expectation. For node-indexed quantities $u_i$ and matrices $B,D\in\mathbb R^{3n\times3}$, we define
		\[
		\mathbb E_n u_i=\frac1n\sum_{i=1}^n u_i,\qquad
		\langle B,D\rangle_n=\frac1nB^\top D=\mathbb E_n B_i^\top D_i .
		\]
		The normalized cross-product $\langle B,D\rangle_n$ is a $3\times3$ matrix, whereas $\langle B,D\rangle_F$ is a scalar. We write $\mathbf1_{\mathcal E}$ for the indicator of an event $\mathcal E$. Empty sums and products equal zero and one, respectively. All logarithms are natural and asymptotics refer to $n\to\infty$.
		
		\section{Problem formulation and main result}\label{sec:main}
		
		\subsection{Observation model and least-squares estimation}
		
		We write
		\[
		O(3)=\{Q\in\mathbb R^{3\times3}:Q^\top Q=I_3\},\qquad
		\mathcal X=\{X\in\mathbb R^{3n\times3}: X_i\in O(3),\ 1\le i\le n\}.
		\]
		The ground truth $Z\in\mathcal X$ is the vertical stack of the unknown matrices $Z_1,\ldots,Z_n\in O(3)$. For deterministic $Z$ and noise level $\sigma=\sigma_{n}\ge0$, we observe
		\[
		A_{ij}=Z_{i}Z_{j}^\top+\sigma_{n} W_{ij},\qquad W_{ij}=W_{ji}^\top\in\mathbb R^{3\times3}.
		\]
		We stack the matrices and write the resulting matrix as
		\begin{equation}\label{eq:model}
			A=ZZ^\top+\sigma_{n} W,\qquad W=W^\top\in\mathbb R^{3n\times3n}.
		\end{equation}
		Here $W$ follows the unnormalized GOE. Its entries on and above the diagonal are independent, with
		\[
		(W)_{ab}\sim N(0,1)\quad(a<b),\qquad (W)_{aa}\sim N(0,2)
		\qquad(1\le a,b\le3n),
		\]
		where $N(0,v)$ denotes the normal distribution with mean zero and variance $v$.
		
		Synchronization over $O(3)$ aims to estimate a collection of unknown orthogonal matrices from measurements of their pairwise relative transformations. A common approach is to solve the following least-squares problem:
		\begin{equation*}\tag{LS}\label{eq:ls}
			\min_{X_1,\ldots,X_n\in O(3)}
			\sum_{1\le i<j\le n}\|A_{ij}-X_iX_j^\top\|_F^2 .
		\end{equation*}
		For $\sigma>0$, this is also the maximum likelihood problem. The blocks above the diagonal have independent Gaussian errors, and the law of the diagonal blocks $A_{ii}=I_3+\sigma W_{ii}$ does not depend on $Z$.
		
		Since $X_iX_i^\top=I_3$, the squared residual $\|A-XX^\top\|_F^2$ is twice the objective in~\eqref{eq:ls} plus the constant $\sum_i\|A_{ii}-I_3\|_F^2$. Using $X^\top X=nI_3$ gives
		\[
		\|A-XX^\top\|_F^2=\|A\|_F^2+3n^2-2\operatorname{tr}(X^\top AX).
		\]
		Thus~\eqref{eq:ls} is equivalent to the quadratic maximization problem
		\begin{equation}\label{eq:problem}
			\max_{X\in\mathcal X}\ \operatorname{tr}(X^\top AX).
		\end{equation}
		
		Considering right multiplication by a common $Q\in O(3)$ leaves $XX^\top$ unchanged. We therefore compare solutions up to this symmetry. For $X,V\in\mathcal X$, define the orbit and the distance between orbits by
		\[
		[X]=\{XQ:Q\in O(3)\},\qquad d(X,V)=\min_{Q\in O(3)}\|X-VQ\|_F .
		\]
		Although this distance is defined via a minimization problem, it admits a closed-form expression. Moreover, it is straightforward to show that it satisfies the triangle inequality.
		
		To certify global optimality, we use an SDP~\cite{Ling22,Ling23}. We write the matrix $Y=XX^\top$, then $Y$ is positive semidefinite of rank three with $Y_{ii}=I_3$. Therefore dropping the rank constraint leads to the following SDP
		\begin{equation}\label{eq:sdp}
			\max_{Y\in\mathbb R^{3n\times3n}}\ \langle A,Y\rangle_F
			\quad\text{subject to}\quad Y\succeq0,\qquad Y_{ii}=I_3\quad(1\le i\le n).
		\end{equation}
		
		Since $\langle A,XX^\top\rangle_F=\operatorname{tr}(X^\top AX)$, the optimal value of~\eqref{eq:sdp} is an upper bound on that of~\eqref{eq:problem}. If $SS^\top$ solves~\eqref{eq:sdp} for some $S\in\mathcal X$, then $S$ attains this bound and is globally optimal for~\eqref{eq:problem}. If $SS^\top$ is the unique solution of~\eqref{eq:sdp}, every optimizer $X$ of~\eqref{eq:problem} satisfies $XX^\top=SS^\top$ and hence lies in $[S]$.
		
		\subsection{GPM with random initialization}

		\begin{definition}[Projection onto the orthogonal group]\label{def:polar}
			Fix a Borel measurable selection
			\[
			P(B)\in\underset{U\in O(3)}{\arg\min}\ \|B-U\|_F
			=\underset{U\in O(3)}{\arg\max}\ \langle B,U\rangle_F ,\qquad B\in\mathbb R^{3\times3}.
			\]
			For nonsingular $B$, the unique projection is $B(B^\top B)^{-1/2}$. On $3n\times3$ matrices, $P$ acts blockwise. More precisely, for $X=[X^\top_{1},X^\top_{2},\ldots,X^\top_{n}]^\top\in\mathbb R^{3n\times3}$,
			\[
			P(X)=[P(X_{1})^\top,P(X_{2})^\top,\ldots,P(X_{n})^\top]^\top
			\]
		\end{definition}
		With this definition of $P$, the distance $d(X,V)=\min_{Q\in O(3)}\|X-VQ\|_F$ introduced in the preceding subsection admits a closed-form expression, with the minimum attained at $Q=P(V^\top X)$.
		
		We retain the standard GPM update~\cite{LYS23,Ling22} and initialize each block independently from Haar probability measure on $O(3)$, which is invariant under left and right multiplication.
		
		\begin{center}
			\begin{minipage}{\linewidth}
				\refstepcounter{algorithm}\label{alg:gpm}
				\hrule height .8pt\relax
				\vspace{3pt}
				\noindent\textbf{Algorithm~\thealgorithm} GPM with random initialization\par
				\vspace{3pt}\hrule height .4pt\relax\vspace{4pt}
				\noindent\textbf{Input} \enspace The full observation matrix $A$ in~\eqref{eq:model}, including its diagonal blocks.\par
				\begin{enumerate}[label=\small\arabic*:,leftmargin=2.15em,itemsep=1.3pt,topsep=2pt]
					\item Draw $X_1^0,\ldots,X_n^0$ i.i.d.\ from Haar measure on $O(3)$, independently of $W$.
					\item Stack the blocks vertically to form $X^0$ and set $t=0$.
					\item Update $X^{t+1}=P(AX^t)$ simultaneously for $i=1,\ldots,n$.
					\item If the stopping criterion holds, return $X^{t+1}$. Otherwise set $t\gets t+1$ and repeat from step~3.
				\end{enumerate}
				\vspace{2pt}\hrule height .8pt\relax
			\end{minipage}
		\end{center}
		
		For the convergence analysis, we extend the iteration to all $t\ge0$ by
		\begin{equation}\label{eq:gpm}
			X^{t+1}=P(AX^t),\qquad
			X_i^{t+1}=P\left(\sum_{j=1}^n A_{ij}X_j^t\right).
		\end{equation}
		
		\subsection{Main result}
		We first recall the following result of
		Ling~\cite[Theorems~3.1 and~3.2]{Ling22},
		specialized to $d=3$.
		
		\begin{lemma}[Uniqueness of the optimal orbit and tightness
			of the SDP]\label{lem:optimal-orbit}
			There exists an absolute constant $c>0$ such that,
			whenever
			\[
			0\le \sigma_n\le c\sqrt{\frac{n}{\log n}},
			\]
			with probability $1-O(n^{-2})$ as $n\to\infty$,
			there exists $S\in\mathcal X$ such that the set of
			global maximizers of~\eqref{eq:problem} is exactly
			the orbit $[S]$, and $SS^\top$ is the unique solution
			of the SDP~\eqref{eq:sdp}.
		\end{lemma}
		
		The difference in the diagonal entries of the noise matrix
		under our GOE normalization does not affect this result,
		since the diagonal blocks of $A$ contribute only a constant
		to the objectives of both~\eqref{eq:problem}
		and~\eqref{eq:sdp}.
		
		Our main result establishes the global convergence of the GPM
		from independent Haar initialization. In what follows, probability is taken over
		the joint law of $(W,X^0)$, and the implicit constant in the
		probability bound is uniform over all admissible $Z$ and $\sigma_n$.
		
		\Needspace{15\baselineskip}
		\begin{theorem}[Global convergence from random initialization]
			\label{thm:A}
			Let $(X^t)_{t\ge0}$ be the iterates of
			Algorithm~\ref{alg:gpm}. There exists an absolute constant
			$C_*>0$ such that, whenever
			\begin{equation}\label{eq:range}
				0\le \sigma_n\le \sqrt n\,\exp(-C_*\sqrt{\log n}),
			\end{equation}
			with probability $1-O\!\left(e^{-2\sqrt{\log n}}\right)$
			as $n\to\infty$, there exists a global maximizer $S$
			of~\eqref{eq:problem} for which the following statements
			hold simultaneously.
			\begin{enumerate}[label=\textup{(\roman*)},
				leftmargin=2.4em,itemsep=.25em]
				\item There exists an integer
				$0\le s\le\lceil\sqrt{\log n}\rceil+2$ such that
				\[
				d(X^s,S)\le\frac{\sqrt n}{4},\qquad
				d(X^{t+1},S)\le\frac12d(X^t,S)\quad(t\ge s).
				\]
				\item There exists $Q_\infty\in O(3)$ such that
				$X^t\to SQ_\infty$.
			\end{enumerate}
		\end{theorem}
		
		\par\nobreak\noindent The proof of Theorem~\ref{thm:A} is given in Section~\ref{sub:finish}.
		
		The main contribution of this paper lies in (i), we actually prove that, from a random initialization, the GPM iterates enter a neighborhood of a global optimum in finitely many steps, within which they converge linearly to a globally optimal solution. Since the optimal alignment may vary from one iteration to the next, we also bound the lengths of the GPM steps to prove convergence to a single point in part (ii).

		\subsection{Proof strategy}\label{sec:overview}\label{sub:signals}
		\begingroup
		\setlength{\abovedisplayskip}{6pt plus 2pt minus 3pt}
		\setlength{\belowdisplayskip}{6pt plus 2pt minus 3pt}
		From a Haar start, the GPM must build the alignment supplied by spectral initialization~\cite{Ling22}. To track entry into the contraction neighborhood $\mathcal B_S=\{X\in\mathcal X:d(X,S)\le\sqrt n/4\}$, define the overlap matrix $M_t$, its smallest singular value $\beta_t$, and the normalized initial overlap $H$ by
		\begin{equation}\label{eq:overlap}
			M_t=\frac{Z^\top X^t}{n}=\frac1n\sum_{i=1}^n Z_i^\top X_i^t,\qquad
			\beta_t=s_{\min}(M_t),\qquad H=\sqrt n\,M_0 .
		\end{equation}
		By the Procrustes identity~\cite{Sch66}, $d(X^t,Z)^2=2n(3-\|M_t\|_*)$. Each singular value of $M_t$ is at most one, so close alignment requires all three to be near one.
		
		For $\sigma>0$ satisfying~\eqref{eq:range}, set $\lambda=\sqrt n/\sigma$ and $L_t=\lambda M_t$. We track $s_{\min}(L_t)=\lambda\beta_t$.
		
		Set $T=\lceil\sqrt{\log n}\rceil$, fix an absolute constant $K$. We will prove the following in order:
		
		\subsubsection*{Step 1. Growth of the smallest singular value}
		We will show that
		\[
		s_{\min}(L_t)\ge K\qquad\text{for some }0\le t\le T+1.
		\]
		More precisely, we show that there exists a constant $\eta$ depending only on $n$ and an absolute constant $c_{\mathrm g}>0$ , for $j<t$, when $s_{\min}(L_j)\le K$,  we have
		\[
		s_{\min}(L_{j+1})\ge
		\begin{cases}
			c_{\mathrm g}\lambda\,s_{\min}(L_j), & \|L_j\|_F<\eta,\\
			K, & \|L_j\|_F\ge\eta,
		\end{cases}
		.
		\]
		This is the most technically demanding step of the proof. The main difficulty lies in controlling the dependence among the noise terms \(WX^t\) across iterations.
		
		\subsubsection*{Step 2. Entry into the contraction neighborhood}
		We will show that when $s_{\min}(L_t)\ge K$, then $X^{t+1}$ reaches $\mathcal B_S$ . More precisely,
		\[
		s_{\min}(L_t)\ge K\quad\Longrightarrow\quad d(X^{t+1},S)\le\frac{\sqrt n}{4}.
		\]
		The proof of this step is relatively straightforward.
		
		\subsubsection*{Step 3. Linear convergence to the optimal orbit}
		We will show that if $X^s\in\mathcal B_S$, then
		\[
		d(X^{k+1},S)\le\tfrac12d(X^k,S)\quad(k\ge s),\qquad
		X^k\longrightarrow SQ_\infty\quad\text{for some }Q_\infty\in O(3).
		\]
		Our proof closely follows the approach of Ling~\cite{Ling22}. We impose weaker local conditions on the GPM iterates, whereas Ling’s contraction lemma is more general in that it applies to any pair of points satisfying its hypotheses.
		\par\endgroup
		
		\section{One-step prediction of the overlap matrix}\label{sec:predict}
		We bound the error in predicting $M_{t+1}$ by $F_t(L_t)$. Section~\ref{sec:growth} uses this bound to track $s_{\min}(L_t)$. In both sections, $\sigma>0$, $\lambda=\sqrt n/\sigma$, and $L_t=\lambda M_t$. Since $ZZ^\top X^t=nZM_t$, the normalized projection input at node $i$ is
		\[
		\frac{(AX^t)_i}{\sigma\sqrt n}=Z_iL_t+\frac{(WX^t)_i}{\sqrt n}.
		\]
		
		\subsection{Conditional Gaussian representation of the noise term}\label{sec:goe}\label{sub:coordinates}
		
		Set $O_Z=\operatorname{diag}(Z_1,\ldots,Z_n)$ and write
		\[
		\widetilde X^t=O_Z^\top X^t,\qquad
		\widetilde W=O_Z^\top WO_Z,\qquad
		\widetilde Z=O_Z^\top Z .
		\]
		We have $\widetilde Z^\top\widetilde X^t=Z^\top X^t$, so the transformation preserves $M_t$ and $L_t$. Since $O_Z$ is fixed, $\widetilde X^0$ and $\widetilde W$ remain independent. Haar and GOE invariance give $(\widetilde X^0,\widetilde W)\stackrel{\mathrm d}{=}(X^0,W)$. In these coordinates $\widetilde Z_i=I_3$, so every node has the same signal term $L_t$. Indeed,
		\[
		Z_i^\top\frac{(AX^t)_i}{\sigma\sqrt n}
		=L_t+\frac{(\widetilde W\widetilde X^t)_i}{\sqrt n}.
		\]
		If $(AX^t)_i$ is singular, the selection $P$ in Definition~\ref{def:polar} need not commute with this transformation. To preserve the update~\eqref{eq:gpm}, define
		\[
		P_{i,\sigma}(B)=Z_i^\top P(\sigma\sqrt n\,Z_iB),\qquad B\in\mathbb R^{3\times3}.
		\]
		Here $Z_i$ is the original ground-truth block. The matrix $P_{i,\sigma}(B)$ is a nearest orthogonal matrix to $B$ and equals $P(B)$ whenever $B$ is nonsingular.
		
		We omit tildes through Section~\ref{sec:growth}. With $Y_{t,i}$ denoting block $i$ of the noise term $Y_t$, we have
		\[
		Y_t=\frac{WX^t}{\sqrt n},\qquad
		X_i^{t+1}=P_{i,\sigma}(L_t+Y_{t,i}),\qquad M_{t+1}=\mathbb E_n X_i^{t+1}.
		\]
		
		To isolate the part of $Y_t$ determined by earlier products with $W$, we apply block Gram--Schmidt to $X^0,X^1,\ldots$.
		Given orthogonalized blocks $Q_j\in\mathbb R^{3n\times3}$ with $\langle Q_j,Q_k\rangle_n=\mathbf1_{\{j=k\}}I$ for $j,k<t$, define the coefficient matrices $R_{jt}$ and the orthogonal residual $V_t$ by
		\[
		R_{jt}=\langle Q_j,X^t\rangle_n\quad(0\le j<t),\qquad
		V_t=X^t-\sum_{j<t} Q_jR_{jt}.
		\]
		Then $\langle Q_j,V_t\rangle_n=0$ for $j<t$. Since $\langle X^t,X^t\rangle_n=I$, the positive semidefinite square root of the residual Gram matrix is
		\[
		R_{tt}=\langle V_t,V_t\rangle_n^{1/2}
		=\left(I-\sum_{j<t}R_{jt}^\top R_{jt}\right)^{1/2}.
		\]
		Orthogonalization \emph{succeeds} at step $t$ if and only if $V_t$ has full column rank or, equivalently, if $R_{tt}$ is invertible. In this case,
		\begin{equation}\label{eq:2}
			Q_t=V_tR_{tt}^{-1},\qquad X^t=\sum_{j\le t}Q_jR_{jt}.
		\end{equation}
		Thus $\langle Q_t,Q_t\rangle_n=I$ and $\langle Q_j,Q_t\rangle_n=0$ for $j<t$. Initially $R_{00}=I$ and $Q_0=X^0$.
		
		The recorded product $B_t$ and the orthogonal projector $\Pi_t$ onto the column space of $[Q_0,\ldots,Q_t]$ are
		\[
		B_t=\frac{WQ_t}{\sqrt n},\qquad
		\Pi_t=\frac1n\sum_{j\le t}Q_jQ_j^\top,\qquad \Pi_{-1}=0.
		\]
		At each successful step,~\eqref{eq:2} gives $Y_t=\sum_{j\le t}B_jR_{jt}$.
		
		Orthogonalization \emph{reaches} step $t$ exactly when all steps $j<t$ have succeeded, a vacuous condition at $t=0$. Then $X^0,B_0,\ldots,B_{t-1}$ determine $X^t$ and $L_t$ even if $V_t$ loses rank. At the first rank loss, orthogonalization stops and we mark all uncomputed $B_j$, $j\ge t$, by $\dagger\notin\mathbb R^{3n\times3}$. The GPM iteration~\eqref{eq:gpm} continues.
		
		Write $\sigma(\cdot)$ for the $\sigma$-algebra generated by its arguments. The history of the recorded products, including the initial state, is
		\[
		\mathscr H_0=\sigma(X^0),\qquad
		\mathscr H_t=\sigma(X^0,B_0,\ldots,B_{t-1})\quad(t\ge1).
		\]
		Thus $\mathscr H_t$ determines whether orthogonalization reaches step $t$ and, if so, $V_t$, all $R_{jt}$ for $j\le t$, and whether the step succeeds. On success it also determines $Q_t$ and $\Pi_t$.
		
		We use Gaussian conditioning as in approximate message passing~\cite{BM11,JM13}. For adaptive orthogonal directions, see Feng et al.~\cite[Propositions~6.8 and~6.11 and Lemma~6.12]{FVRS22} and Li and Wei~\cite[Section~4.1]{LW23}. Here $Q_t$ has three columns, and $Q_t^\top B_t/\sqrt n=Q_t^\top WQ_t/n$ is symmetric.
		
		\begin{lemma}[Conditional Gaussian representation]\label{lem:goe}
			For each $t\ge0$, let $G_t\in\mathbb R^{3n\times3}$ have independent $N(0,1)$ entries and let $S_t$ be a $3\times3$ GOE matrix. Assume that all $G_t,S_t$ are mutually independent and independent of $X^0$. In the conditional Gaussian construction, generate the recorded product $B_t$ after each successful orthogonalization by
			\begin{equation}\label{eq:3}
				B_t=\sum_{j<t}Q_j\langle B_j,Q_t\rangle_n
				+(I-\Pi_t)G_t+\frac{Q_tS_t}{\sqrt n}.
			\end{equation}
			Then $X^0$ and the record $(B_t)_{t\ge0}$, including all markers $\dagger$, have the same joint law as in the GOE model with $B_t=WQ_t/\sqrt n$ at each successful step.
		\end{lemma}
		\begin{proof}
			Set $U_j=Q_j/\sqrt n$. Then $U_j$ has orthonormal columns and $B_j=WU_j$ in the original GOE model. By symmetry of $W$, the component of $B_t$ in the span of the preceding blocks satisfies
			\[
			\Pi_{t-1}B_t=\sum_{j<t}U_jB_j^\top U_t
			=\sum_{j<t}Q_j\langle B_j,Q_t\rangle_n .
			\]
			Write $\operatorname{ran}$ for the range. We prove by induction that whenever step $t$ is reached, conditional on $\mathscr H_t$ the compression of $W$ to $\operatorname{ran}(I-\Pi_{t-1})$ has the GOE law in every $\mathscr H_t$-measurable orthonormal basis. This holds at $t=0$ by independence of $W$ and $X^0$ and orthogonal invariance.
			
			Suppose the claim holds and step $t$ succeeds. Complete $U_t$ to an orthonormal basis $[U_t,V]$ of this subspace by projecting and orthogonalizing the standard basis vectors in a fixed order, so that $V$ is $\mathscr H_t$-measurable. Write
			\[
			[U_t,V]^\top W[U_t,V]
			=\begin{pmatrix}\widehat S_t&C_t^\top\\ C_t&W_{\rm rem}\end{pmatrix},
			\]
			where $\widehat S_t,C_t,W_{\rm rem}$ are conditionally independent, the diagonal blocks have GOE laws, and $C_t$ has independent standard normal entries. Hence
			\[
			(I-\Pi_{t-1})B_t=U_t\widehat S_t+VC_t.
			\]
			Conditional on $\mathscr H_t$, $\widehat S_t$ has the law of $S_t$ and $VC_t$ has independent centered Gaussian columns with covariance $VV^\top=I-\Pi_t$. This gives the conditional law in~\eqref{eq:3}.
			
			Given $\mathscr H_t$, on success $B_t$ is determined by $(\widehat S_t,C_t)$ and conversely $\widehat S_t=U_t^\top B_t$, $C_t=V^\top B_t$. Thus
			\[
			\mathscr H_{t+1}=\sigma\bigl(X^0,(B_j)_{0\le j<t},\widehat S_t,C_t\bigr).
			\]
			By conditional independence, $W_{\rm rem}$ retains its GOE law given $\mathscr H_{t+1}$. Any other $\mathscr H_{t+1}$-measurable orthonormal basis of the remaining subspace has the form $VO$ with $O$ orthogonal and fixed given $\mathscr H_{t+1}$. Orthogonal invariance gives the same law for $O^\top W_{\rm rem}O$. If this subspace is zero, the block is empty and the next residual vanishes.
			
			Thus~\eqref{eq:3} matches the conditional law of $B_t$ at each successful step. Since $\mathscr H_t$ determines whether to stop, iterated conditioning gives the asserted joint law.
		\end{proof}
		
		On success at step $t$, \eqref{eq:3} gives $\operatorname{ran}(B_j-G_j)\subseteq\operatorname{ran}\Pi_j$ for $j\le t$, so $\langle B_j,Q_t\rangle_n=\langle G_j,Q_t\rangle_n$ for $j<t$. Expanding $\Pi_tG_t$ yields
		\begin{equation}\label{eq:4}
			\begin{aligned}
				D_{jt}&=\mathbf1_{\{j<t\}}\langle G_j,Q_t\rangle_n
				-\langle Q_j,G_t\rangle_n+\mathbf1_{\{j=t\}}S_t/\sqrt n,\qquad j\le t,\\
				B_t&=G_t+\sum_{j\le t}Q_jD_{jt},\qquad Y_t=\sum_{j\le t}B_jR_{jt}.
			\end{aligned}
		\end{equation}
		
		\subsection{The single-node reference process}\label{sec:ref}
		
		In~\eqref{eq:4}, all nodes share the random coefficient matrices $R_{jt}$ and $D_{jt}$. The single-node reference process replaces them by deterministic matrices $r_{jt}$ and $d_{jt}$ defined through expectations of the reference variables. It also omits $L_t$ from the projection input while retaining the dependence on earlier Gaussian draws. For a related coupling by moment matching, see~\cite[Definitions~1 and~2 and Theorem~3]{Reeves25}.
		
		\begin{definition}[Single-node reference process]\label{def:ref}
			All matrices are real $3\times3$ matrices. Let $x_0$ be Haar-distributed on $O(3)$. Independently of $x_0$, draw $g_0,g_1,\ldots$ with all entries i.i.d.\ $N(0,1)$. The single-node history before drawing $g_t$ is
			\[
			\mathscr A_0=\sigma(x_0),\qquad
			\mathscr A_t=\sigma(x_0,g_0,\ldots,g_{t-1})\quad(t\ge1).
			\]
			For $t=0,1,\ldots$, define
			\[
			r_{jt}=\mathbb E(q_j^\top x_t)\quad(j<t),\qquad
			v_t=x_t-\sum_{j<t}q_jr_{jt},\qquad
			r_{tt}=\big(\mathbb E(v_t^\top v_t)\big)^{1/2}.
			\]
			If $r_{tt}\succ0$, set $q_t=v_t r_{tt}^{-1}$ (in particular, $r_{00}=I$ and $q_0=x_0$) and let
			\begin{equation}\label{eq:5}
				\begin{aligned}
					d_{jt}&=\mathbb E(g_j^\top q_t)\quad(j<t),\qquad d_{tt}=0,\\
					b_t&=g_t+\sum_{j<t}q_jd_{jt},\qquad
					y_t=\sum_{j\le t} b_jr_{jt},\qquad x_{t+1}=P(y_t).
				\end{aligned}
			\end{equation}
		\end{definition}
		
		The reference variables $(x_t,q_t,b_t,y_t)$ correspond to $(X^t,Q_t,B_t,Y_t)$, respectively. The expectations defining $r_{jt}$ and $d_{jt}$ are unconditional. Whenever the recursion is defined through $q_t$, both $x_t$ and $q_t$ are $\mathscr A_t$-measurable. Proposition~\ref{prop:gamma} proves by induction that $r_{t+1,t+1}\succ0$.
		
		\begin{lemma}[Conditional law and second moments]\label{lem:moment}
			Suppose the reference process is defined through $q_t$. Then $r_{jk},d_{jk}$ are scalar multiples of the identity for $0\le j\le k\le t$. Let $\gamma_t$ denote the scalar factor in $r_{tt}$ and $m_t$ the conditional mean of the reference input $y_t$, so that
			\[
			r_{tt}=\gamma_t I,\qquad
			m_t=\mathbb E[y_t\mid\mathscr A_t]
			=\sum_{j<t} b_jr_{jt}+\sum_{j<t}q_jd_{jt}r_{tt}.
			\]
			Then
			\[
			y_t=m_t+\gamma_t g_t,\qquad 0<\gamma_t\le1,\qquad
			g_t\text{ is independent of }\mathscr A_t .
			\]
			With the absolute constant $B_y=6$, the second moments satisfy
			\[
			\mathbb E\|m_t\|_F^2\le\mathbb E\|y_t\|_F^2\le B_y^2.
			\]
		\end{lemma}
		\proofref{Lemma}{lem:moment}{ap:moment}
		
		\subsection{The mean projection map and its growth properties}\label{sub:average}
		
		By Lemma~\ref{lem:moment} and Proposition~\ref{prop:gamma}, the reference input $y_t$ in Definition~\ref{def:ref} is nonsingular and hence has a unique projection almost surely. For fixed $L\in\mathbb R^{3\times3}$, define the mean projection map by
		\[
		F_t(L)=\mathbb E P(y_t+L).
		\]
		The expectation is over the single-node reference process. Section~\ref{sec:emp} evaluates the resulting deterministic map at the random matrix $L_t$.
		
		Let $E_{ij}=e_ie_j^\top$ for the standard basis $(e_i)$ of $\mathbb R^3$. For smooth $F$ on $\mathbb R^{3\times3}$, write $DF(L)[D]$ for the directional derivative and, for $k\ge1$, set
		\[
		\|D^kF(L)\|_{\rm op}
		=\sup_{\|D_1\|_F=\cdots=\|D_k\|_F=1}
		\|D^kF(L)[D_1,\ldots,D_k]\|_F .
		\]
		
		\Needspace{11\baselineskip}
		\begin{lemma}[Derivative of the mean projection at the origin]\label{lem:smooth}
			Under the assumptions of Lemma~\ref{lem:moment}, $F_t$ is smooth and $F_t(0)=0$. There is a scalar $a_t$ such that
			\[
			DF_t(0)[D]=a_tD\qquad(D\in\mathbb R^{3\times3}).
			\]
			For every integer $k\ge1$, there is a constant $C_k^{\rm der}>0$ depending only on $k$ and the fixed dimension such that
			\begin{equation}\label{eq:6}
				a_t=\frac{\mathbb E\langle x_{t+1},g_t\rangle_F}{9\gamma_t},
				\qquad \sup_{L\in\mathbb R^{3\times3}}\|D^k F_t(L)\|_{\rm op}\le C_k^{\rm der}\gamma_t^{-k}.
			\end{equation}
		\end{lemma}
		\proofref{Lemma}{lem:smooth}{ap:smooth}
		
		With $G=g_0/\sqrt3$, \eqref{eq:6} gives $a_0=(\sqrt3/9)\operatorname{tr}\mathbb E[P(G)G^\top]$. This Gaussian moment also appears in Bandeira, Kennedy, and Singer~\cite[Lemma~6]{BKS16}. To bound $a_t$ uniformly even when $m_t\ne0$, set
		\[
		\phi(B)=\|B\|_*=\max_{U\in O(3)}\langle U,B\rangle_F,\qquad
		\operatorname{skew}(B)=\frac{B-B^\top}{2}.
		\]
		At nonsingular $B$, $\nabla\phi(B)=P(B)$~\cite[Eq.~(2.9)]{RFP10}. As shown in Appendix~\ref{ap:gamma}, $L\mapsto\mathbb E\phi(y_t+L)$ has gradient $F_t$. Its second derivative at zero along any unit direction $D$ is therefore $\langle D,DF_t(0)[D]\rangle_F=a_t$. The next bound can also be derived from~\cite[Eq.~(59)]{GL17}.
		
		\begin{lemma}[Directional curvature of the nuclear norm]\label{lem:curvature}
			Let $B\in\mathbb R^{3\times3}$ be nonsingular and let $U=P(B)$. Then $\nabla\phi(B)=U$ and, for any $D\in\mathbb R^{3\times3}$,
			\begin{equation}\label{eq:7}
				D^2\phi(B)[D,D]\ge
				\frac{\|\operatorname{skew}(U^\top D)\|_F^2}{\|B\|_F}.
			\end{equation}
		\end{lemma}
		\proofref{Lemma}{lem:curvature}{ap:curve}
		
		With $B_y$ as in Lemma~\ref{lem:moment}, set
		\begin{equation}\label{eq:aref}
			\underline a=\frac{1}{3B_y},\qquad \alpha=\frac{1}{\sqrt3\,\underline a}>1 .
		\end{equation}
		
		\begin{proposition}[Existence of the reference process and a lower bound on $a_t$]\label{prop:gamma}
			The recursion in Definition~\ref{def:ref} is well defined at every finite step. For all $t\ge0$,
			\[
			a_t\ge\underline a,\qquad
			\gamma_{t+1}\ge\sqrt3\,a_t\gamma_t>0,\qquad \gamma_0=1 .
			\]
			In particular,
			\begin{equation}\label{eq:7a}
				\underline a^{\,t}\le\prod_{j<t}a_j\le 3^{-t/2}\gamma_t\le 3^{-t/2},
				\qquad \gamma_t^{-1}\le\alpha^t .
			\end{equation}
		\end{proposition}
		\proofref{Proposition}{prop:gamma}{ap:gamma}
		
		For $t\ge0$ and $L\in\mathbb R^{3\times3}$, Taylor's formula together with $F_t(0)=0$ and $DF_t(0)[L]=a_tL$ gives
		\[
		F_t(L)-a_t L=\int_0^1(1-s)D^2F_t(sL)[L,L]\,ds .
		\]
		Combining \eqref{eq:6} and \eqref{eq:7a}, we find that for every integer $p\ge0$ and all $0\le t\le p$,
		\begin{equation}\label{eq:8}
			\|F_t(L)-a_t L\|_F\le C\gamma_t^{-2}\|L\|_F^2
			\le C\alpha^{2p}\|L\|_F^2 .
		\end{equation}
		
		\subsubsection*{A lower bound on the smallest singular value}\label{sec:transition}
		
		The remainder bound in~\eqref{eq:8} can exceed $a_t s_{\min}(L)$. To control the first update after $\|L_t\|_F$ reaches the small-signal cutoff, Lemma~\ref{lem:cross} uses the following direct lower bound.
		
		\begin{lemma}[Smallest singular value of the mean projection]\label{lem:weak}
			There is an absolute constant $c>0$ such that, for every $L_*\ge1$, every $t\ge0$, and every $L\in\mathbb R^{3\times3}$ with $\|L\|_F\le L_*$,
			\begin{equation}\label{eq:9}
				s_{\min}(F_t(L))\ge
				\frac{c\gamma_t^4}{(1+L_*)^5}\,s_{\min}(L)
				\ge\frac{c\alpha^{-4t}}{(1+L_*)^5}s_{\min}(L).
			\end{equation}
		\end{lemma}
		\proofref{Lemma}{lem:weak}{ap:weak}
		
		\subsection{One-step prediction and finite-sample errors}\label{sec:emp}\label{def:history}
		
		\subsubsection*{Projection error under jointly Gaussian perturbations}\label{sec:jump}
		For nonasymptotic estimates in approximate message passing, see Li and Wei~\cite{LW23} and Reeves~\cite[Theorem~4]{Reeves25}. The latter bound requires Lipschitz maps, whereas $P(\pm\varepsilon I_3)=\pm I_3$ for every $\varepsilon>0$. We bound the expected projection error under jointly Gaussian perturbations, with a weight to control empirical cross-moments.
		
		In the next lemma and its proof, we identify $\mathbb R^{3\times3}$ isometrically with $\mathbb R^9$ and apply $P$ after reshaping vectors into matrices.
		\Needspace{14\baselineskip}
		
		\begin{lemma}[Weighted perturbation bound for the projection]\label{lem:jump}
			Let $m\in\mathbb R^9$ and $\gamma>0$ be deterministic. Suppose $g\sim N(0,I_9)$ and the perturbation $\Delta\in\mathbb R^9$ is jointly Gaussian with $g$. The perturbation $\Delta$ may have nonzero mean and singular covariance. Define the unperturbed input $B$ and the root mean square size $\delta$ of the perturbation by
			\[
			B=m+\gamma g,\qquad \delta=(\mathbb E\|\Delta\|^2)^{1/2}.
			\]
			Then there is an absolute constant $C>0$ such that
			\begin{equation}\label{eq:10}
				\mathbb E\big[(1+\|g\|)\|P(B+\Delta)-P(B)\|\big]\le C\delta/\gamma .
			\end{equation}
			The two projections may use different measurable selections. If the distributional assumptions hold conditional on a $\sigma$-algebra $\mathscr F$ and $m,\gamma$ are $\mathscr F$-measurable, then \eqref{eq:10} holds with expectations replaced by $\mathbb E[\,\cdot\mid\mathscr F]$ and $\delta$ by $(\mathbb E[\|\Delta\|^2\mid\mathscr F])^{1/2}$.
		\end{lemma}
		\proofref{Lemma}{lem:jump}{ap:jump}
		
		\begin{remark}[Measurability of the conditional mean]
			Without the requirement that $m$ be fixed given $\mathscr F$, we could take $m=-\gamma g$, giving $B=0$. Taking $\Delta=-sP(0)$ for $s>0$ gives $\delta=\sqrt3s\to0$ as $s\downarrow0$, yet $P(B+\Delta)=-P(0)$, so~\eqref{eq:10} fails.
		\end{remark}
		
		\subsubsection*{Reference copies and one-step prediction}
		In the conditional Gaussian construction of Lemma~\ref{lem:goe}, let $\mathscr I_t$ record $X^0$ and all Gaussian draws before step $t$. Write $\mathbb E_t$ for conditional expectation given this history, so that
		\[
		\mathscr I_t=\sigma\big(X^0,(G_j,S_j)_{0\le j<t}\big),\qquad
		\mathbb E_t[\,\cdot\,]=\mathbb E[\,\cdot\mid\mathscr I_t].
		\]
		By~\eqref{eq:3}, $\mathscr H_t\subseteq\mathscr I_t$, and $(G_t,S_t)$ is independent of $\mathscr I_t$. Whenever orthogonalization reaches step $t$, $\mathscr I_t$ determines $X^t,L_t$, all $R_{jt}$ for $j\le t$, and hence whether the step succeeds. On success it determines $Q_t$ as well.
		For measurability we extend partially defined quantities by zero off their domains. The stopped product record retains the symbol $\dagger$ in all uncomputed slots.
		
		Write $G_{j,i}$ for the $i$th block of three rows of $G_j$, and similarly for $Q_j,B_j$ and other block matrices. The reference copy at node $i$ uses $(X_i^0,G_{0,i},G_{1,i},\ldots)$ in Definition~\ref{def:ref}. Its single-node history is $\mathscr A_t^{(i)}=\sigma(X_i^0,(G_{j,i})_{0\le j<t})\subseteq\mathscr I_t$.
		Stacking the $3\times3$ blocks in node order gives $3n\times3$ matrices $\bar X^t,\bar Q_t,\bar B_t,\bar Y_t$. With $(i)$ indexing the $i$th copy,
		\[
		\bar X_i^t=x_t^{(i)},\qquad \bar Q_{t,i}=q_t^{(i)},\qquad
		\bar B_{t,i}=b_t^{(i)},\qquad \bar Y_{t,i}=y_t^{(i)} .
		\]
		These copies are i.i.d.\ across nodes and continue to evolve even if block orthogonalization stops.
		By Lemma~\ref{lem:moment},
		\[
		\bar m_t=\mathbb E_t\bar Y_t,\qquad
		\bar Y_{t,i}=\bar m_{t,i}+\gamma_tG_{t,i}.
		\]
		Here $\bar m_{t,i}$ is the $i$th copy of $m_t$. When orthogonalization succeeds at step $t$, write $m_t^{\mathrm{act}}=\mathbb E_tY_t$ for the conditional mean of the GPM noise term.
		
		For $L\in\mathbb R^{3\times3}$, define the shifted reference update by
		\[
		\widehat X_i^{t+1}(L)=P(\bar Y_{t,i}+L),\qquad
		\widehat X^{t+1}(0)=\bar X^{t+1}.
		\]
		Only the unshifted update $\bar X^{t+1}$ enters the reference recursion. At a successful step we use the same shift $L_t$ in both projection inputs. Adding and subtracting the average of $\widehat X_i^{t+1}(L_t)$ gives
		\begin{equation}\label{eq:emp-split}
			\begin{aligned}
				M_{t+1}-F_t(L_t)
				={}&\mathbb E_n\big[X_i^{t+1}-\widehat X_i^{t+1}(L_t)\big]\\
				&+\mathbb E_n\widehat X_i^{t+1}(L_t)-F_t(L_t).
			\end{aligned}
		\end{equation}
		The common random shift $L_t$ can make the shifted projections dependent across nodes. To bound the second term, Lemma~\ref{lem:emp-shift} uses the $\mathscr I_t$-measurability of $L_t$.
		
		\subsubsection*{Error scales and recursive bounds}
		For simultaneous control over steps $0,\ldots,T$, we use the scales
		\begin{equation}\label{eq:scales}
			\begin{aligned}
				T&=\lceil\sqrt{\log n}\rceil,\qquad N=T+1,\qquad b=n^{-1/2},\\
				\ell_n&=2\sqrt{\log n},\qquad \scaleD=e^{\ell_n},\qquad R=\scaleD^2,\qquad L_*=\scaleD^3.
			\end{aligned}
		\end{equation}
		With $\alpha$ from~\eqref{eq:aref}, set
		\begin{equation}\label{eq:unified-J}
			q>15+4\log\alpha,\qquad \Gamma=\alpha^T,\qquad J=\scaleD^q .
		\end{equation}
		The estimates below hold for all sufficiently large $n$, with the threshold depending only on the absolute constants fixed above.
		Then $N\le n$, so at most $3N\le3n$ mutually orthogonal columns are needed. Since $T\le\ell_n$, $N\le\scaleD$, and $\Gamma\le\scaleD^{\log\alpha}$,
		\begin{equation}\label{eq:J-check}
			\begin{aligned}
				\Gamma^4(1+L_*)^5&\le 2^5\scaleD^{15+4\log\alpha}=o(J),\\
				N^3\Gamma^4R^4&\le \scaleD^{11+4\log\alpha}=o(J).
			\end{aligned}
		\end{equation}
		The first bound in~\eqref{eq:J-check}, together with~\eqref{eq:7a}, \eqref{eq:8} for $p=T$, and~\eqref{eq:9}, yields uniformly for $0\le t\le T$
		\begin{equation}\label{eq:emp-scale}
			\begin{aligned}
				\gamma_t^{-1}&\le \Gamma\le J,\\
				\|F_t(L)-a_tL\|&\le J\|L\|^2,\\
				s_{\min}(F_t(L))&\ge J^{-1}s_{\min}(L) \qquad (\|L\|\le L_*).
			\end{aligned}
		\end{equation}
		The second line of~\eqref{eq:J-check} bounds the coefficients in the finite-sample estimates of Appendix~\ref{ap:step}.
		
		To bound empirical cross-moments involving $G_j$ and $\bar Q_j$ for $j<t$, we use the weighted norm on $\mathbb R^{3n\times3}$ defined for $w_i>0$ by
		\[
		|V|_w=\mathbb E_n\big[w_i\|V_i\|\big].
		\]
		For $0\le t\le T$, set
		\[
		\begin{aligned}
			w_{-1,i}&=1,\qquad w^-_{t,i}=w_{t-1,i}+\|\bar Q_{t,i}\|,\\
			w_{t,i}&=w^-_{t,i}+\|G_{t,i}\|
			=1+\sum_{j=0}^t(\|\bar Q_{j,i}\|+\|G_{j,i}\|).
		\end{aligned}
		\]
		Thus, for $j<t$,
		\[
		\|\langle G_j,V\rangle_n\|\le |V|_{w_{t-1}},\qquad
		\|\langle\bar Q_j,V\rangle_n\|\le |V|_{w_{t-1}} .
		\]
		Whenever orthogonalization reaches step $t$, define the trajectory error $E_t$ and the combined error scale $\xi_t$ by
		\begin{equation}\label{eq:emp-error}
			\begin{aligned}
				E_t={}&|X^t-\bar X^t|_{w_{t-1}}
				+\sum_{j<t}|Q_j-\bar Q_j|_{w_{t-1}}\\
				&+\sum_{k<t}\sum_{j\le k}
				\big(\|R_{jk}-r_{jk}\|+\|D_{jk}-d_{jk}\|\big),\\
				\xi_t={}&E_t+b .
			\end{aligned}
		\end{equation}
		The initial states coincide, so $E_0=0$ and $\xi_0=b$. Since $w_{t-1}$ and all terms defining $E_t$ are $\mathscr I_t$-measurable, so is $\xi_t$.
		
		\begin{proposition}[One-step prediction and trajectory error]\label{prop:step}
			In the conditional Gaussian construction~\eqref{eq:3}, generate $B_0,\ldots,B_T$, stopping early only at the first rank loss during orthogonalization.
			There is an event of probability at least $1-C/\scaleD$ on which the following implication holds simultaneously for all $0\le t\le T$.
			Suppose the first $t$ orthogonalizations, at steps $0,\ldots,t-1$, have succeeded \textup{(a vacuous condition at $t=0$)}. If $\xi_t\le J^{-1}$ and $\|L_t\|\le L_*$, then orthogonalization also succeeds at step $t$ and
			\begin{equation}\label{eq:14}
				\begin{aligned}
					\|M_{t+1}-F_t(L_t)\|&\le J\xi_t,\\
					E_{t+1}&\le J(\xi_t+\|L_t\|).
				\end{aligned}
			\end{equation}
		\end{proposition}
		\proofref{Proposition}{prop:step}{ap:step}
		
		\Needspace{7\baselineskip}
		At a successful step, set $\Delta_i=Y_{t,i}-\bar Y_{t,i}$. Conditional on $\mathscr I_t$, $\Delta_i$ is affine in $(G_t,S_t)$ and $L_t$ is fixed. Both input differences below are therefore jointly Gaussian with $G_{t,i}$. The two bounds in~\eqref{eq:14} use Lemma~\ref{lem:jump} with the following comparisons for $Y_{t,i}+L_t$.
		\[
		\begin{array}{c@{\qquad}c@{\qquad}c}
			\text{Comparison target} & \text{Reference input} & \text{Input difference}\\[2pt]
			\widehat X_i^{t+1}(L_t) & \bar m_{t,i}+L_t+\gamma_tG_{t,i} & \Delta_i\\
			\bar X_i^{t+1} & \bar m_{t,i}+\gamma_tG_{t,i} & \Delta_i+L_t .
		\end{array}
		\]
		
		\Needspace{9\baselineskip}
		\section{Signal growth under random initialization}\label{sec:growth}
		Assume $\sigma>0$ satisfies~\eqref{eq:range}. Our analysis draws on error estimates relative to the signal scale in phase retrieval~\cite{LPXH} and hitting-time estimates in binary synchronization~\cite{LFW23}.
		
		\subsection{The normalized initial overlap}
		With $H=\sqrt n\,M_0$ and $\scaleD=e^{2\sqrt{\log n}}$ as in~\eqref{eq:overlap} and~\eqref{eq:scales}, define
		\[
		\mathcal H=\{\|H\|_F\le\scaleD,\ s_{\min}(H)\ge\scaleD^{-1}\}.
		\]
		The following estimates depend only on $X^0$ and $Z$.
		\begin{lemma}[Small-ball probability for the normalized initial overlap]\label{lem:init}
			For all $n\ge8$, $x>0$, and $\sigma\ge0$,
			\begin{equation}\label{eq:hsmall}
				\mathbb E\|H\|_F^2=3,\qquad \mathbb P\{s_{\min}(H)\le x\}\le Cx .
			\end{equation}
			In particular, $H$ is almost surely invertible and $\mathbb P(\mathcal H^c)\le C/\scaleD$.
		\end{lemma}
		\proofref{Lemma}{lem:init}{ap:init}
		
		\Needspace{9\baselineskip}
		\subsection{Normalized growth in the small-signal regime}
		Fix $q>15+4\log\alpha$ as in~\eqref{eq:unified-J} and assume
		\begin{equation}\label{eq:window}
			T=\lceil\sqrt{\log n}\rceil,\qquad
			\ell_n=2\sqrt{\log n},\qquad \scaleD=e^{\ell_n},\qquad
			J=\scaleD^q,\qquad \lambda\ge J^{10}.
		\end{equation}
		Then $J\ge\scaleD^2$ and $T/J=o(\scaleD^{-1})$. For $C_*\ge20q$, the noise bound~\eqref{eq:range} implies $\lambda=\sqrt n/\sigma\ge J^{10}$.
		
		The linear part of the prediction $\lambda F_t(L_t)$ for $L_{t+1}$ is $\lambda a_tL_t$. Since $L_0=b\lambda H$, we define the growth scale by
		\begin{equation}\label{eq:ht}
			h_0=b\lambda,\qquad h_{t+1}=\lambda a_t h_t,\qquad
			h_t=b\lambda^{t+1}\prod_{j<t}a_j .
		\end{equation}
		The singular value perturbation bound gives
		\[
		s_{\min}(L_t)\ge h_t\bigl(s_{\min}(H)-\|L_t/h_t-H\|_F\bigr).
		\]
		
		For fixed $K>0$ independent of $n$, let $\tau$ be the first exit time from the small-signal regime and $\tau_K$ the first time $s_{\min}(L_t)$ reaches $K$. Explicitly,
		\begin{equation}\label{eq:threshold-K}
			\begin{aligned}
				\tau   &=\inf\{t\ge0:\|L_t\|_F\ge\eta\},\qquad \eta=J^{-3},\\
				\tau_K &=\inf\{t\ge0:s_{\min}(L_t)\ge K\}.
			\end{aligned}
		\end{equation}
		We take $\inf\varnothing=+\infty$.
		
		In the conditional Gaussian construction of Lemma~\ref{lem:goe}, let $\mathcal E_{\rm step}$ be the event given by Proposition~\ref{prop:step} on which its implication holds simultaneously for all $0\le t\le T$. Set
		\[
		\mathcal E_{\rm grow}=\mathcal H\cap\mathcal E_{\rm step}.
		\]
		We use the record $B_0,\ldots,B_T$ up to the first rank loss and compute $\tau$ and $\tau_K$ only from the iterates generated by this record and $X^0$. The following estimates hold for all sufficiently large $n$.
		\begin{lemma}[Normalized error]\label{lem:track}
			On $\mathcal E_{\rm grow}$, every orthogonalization required to generate $X^0,\ldots,X^{\min(\tau,T)}$ succeeds, and for $0\le t\le\min(\tau,T)$ we have
			\begin{equation}\label{eq:15}
				\left\|\frac{L_t}{h_t}-H\right\|_F\le \frac{t}{J},\qquad
				E_t\le J^2h_{t-1}\quad(t\ge1).
			\end{equation}
		\end{lemma}
		
		\begin{proof}
			Initially, $L_0=h_0H$ and $E_0=0$. Suppose the process has generated $X^t$ for some $t\le\min(\tau,T)$ and that~\eqref{eq:15} holds at this time.
			Since $T/J\le1/(2\scaleD)$, on $\mathcal H$ the triangle inequality and the singular value perturbation bound give
			\begin{equation}\label{eq:tracksize}
				\|L_t\|_F\le 2\scaleD h_t,\qquad s_{\min}(L_t)\ge h_t/(2\scaleD).
			\end{equation}
			By Proposition~\ref{prop:gamma}, $h_{j+1}/h_j=\lambda a_j\ge\lambda\underline a>1$.
			Hence $b/h_t\le b/h_0=1/\lambda$ and, for $t\ge1$,
			$E_t/h_t\le J^2/(\lambda\underline a)$. Together with~\eqref{eq:window}, these inequalities yield
			\begin{equation}\label{eq:trackerr}
				\frac{\xi_t}{h_t}=\frac{E_t+b}{h_t}
				\le\frac{J^2/\underline a+1}{\lambda}\le J^{-5}.
			\end{equation}
			At $t=0$, the same estimate follows from $\xi_0/h_0=1/\lambda$.
			
			Now suppose $t<\min(\tau,T)$, so that $\|L_t\|_F<\eta$. Then~\eqref{eq:tracksize} and~\eqref{eq:trackerr} give
			\[
			h_t\le2\scaleD\eta,\qquad \xi_t\le2\scaleD\eta J^{-5}\le J^{-1},
			\qquad \|L_t\|_F\le\scaleD^3 .
			\]
			By Proposition~\ref{prop:step}, orthogonalization succeeds at step $t$. Using~\eqref{eq:14} and $\scaleD\le\sqrt J$, we obtain
			\[
			E_{t+1}\le J(\xi_t+\|L_t\|_F)
			\le J(J^{-5}+2\scaleD)h_t\le J^2h_t .
			\]
			Combining the prediction error bound in~\eqref{eq:14} with the quadratic remainder bound in~\eqref{eq:emp-scale} gives
			\begin{align*}
				\left\|\frac{L_{t+1}}{h_{t+1}}-\frac{L_t}{h_t}\right\|_F
				&=\frac{\|M_{t+1}-a_tL_t\|_F}{a_th_t}\\
				&\le\frac{J}{\underline a}
				\left(\frac{\xi_t}{h_t}+\frac{\|L_t\|_F^2}{h_t}\right)
				\le\frac{J}{\underline a}\big(J^{-5}+2\scaleD\eta\big)\le\frac1J.
			\end{align*}
			The last two inequalities use $\|L_t\|_F/h_t\le2\scaleD$, $\eta=J^{-3}$, and $\scaleD\le\sqrt J$.
			At time $t+1$, the triangle inequality now gives~\eqref{eq:15}. The induction step requires $\|L_t\|_F<\eta$ only before the update. Hence~\eqref{eq:15}--\eqref{eq:trackerr} hold even at $t=\min(\tau,T)$.
		\end{proof}
		
		On $\mathcal E_{\rm grow}$, $|s_i(L_t/h_t)-s_i(H)|\le t/J\le s_i(H)/2$ for $t\le\min(\tau,T)$ by~\eqref{eq:15} and $T/J=o(\scaleD^{-1})$. Hence~\eqref{eq:ht} gives $s_i(M_{t+1})/s_i(M_t)\ge\lambda\underline a/3>1$ for $t<\min(\tau,T)$ and $i=1,2,3$. Since $L_t=\lambda M_t$, the same growth bound holds for $L_t$. This gives the first case of Step~1 in Section~\ref{sec:overview} with $c_{\mathrm g}=\underline a/3$.
		
		\subsection{Growth of the smallest singular value after exit}
		\begin{lemma}[Reaching the threshold $K$ within one more step]\label{lem:cross}
			Fix $K>0$. For all sufficiently large $n$ (depending on $K$), the following implication holds on $\mathcal E_{\rm grow}$. If $\tau\le T$, then $\tau_K\le\tau+1$.
		\end{lemma}
		
		\begin{proof}
			If $s_{\min}(L_\tau)\ge K$, then $\tau_K\le\tau$. Otherwise, \eqref{eq:tracksize} gives
			$\eta\le\|L_\tau\|_F\le2\scaleD h_\tau$ and $h_\tau/(2\scaleD)\le s_{\min}(L_\tau)<K$.
			Combining these bounds with~\eqref{eq:trackerr} and using $\scaleD\ge4K$, we obtain
			\[
			\frac{\eta}{2\scaleD}\le h_\tau\le2\scaleD K,\qquad
			\|L_\tau\|_F\le4K\scaleD^2\le\scaleD^3,\qquad
			\xi_\tau\le2\scaleD KJ^{-5}\le J^{-1}.
			\]
			Proposition~\ref{prop:step} now ensures that orthogonalization succeeds at step $\tau$. Combining~\eqref{eq:emp-scale}, \eqref{eq:14}, and~\eqref{eq:trackerr} yields
			\begin{align*}
				s_{\min}(M_{\tau+1})
				&\ge s_{\min}(F_\tau(L_\tau))-\|M_{\tau+1}-F_\tau(L_\tau)\|_F\\
				&\ge \frac{h_\tau}{2J\scaleD}-J\xi_\tau
				\ge \left(\frac1{2J\scaleD}-J^{-4}\right)h_\tau
				\ge\frac{h_\tau}{4J\scaleD}.
			\end{align*}
			Since $\lambda\ge J^{10}$ and $\eta=J^{-3}$,
			\[
			s_{\min}(L_{\tau+1})=\lambda\beta_{\tau+1}
			\ge\frac{\lambda\eta}{8J\scaleD^2}
			\ge\frac{J^6}{8\scaleD^2}>K .
			\]
			The last inequality holds for fixed $K$ and all sufficiently large $n$. The argument applies when $\tau=0$ since $L_0=h_0H$ and $\xi_0=b$. When $\tau=T$, Proposition~\ref{prop:step} still applies because $B_T$ is the last product needed to generate $X^{T+1}$.
		\end{proof}
		
		For $\tau\le T$, the initial phase requires orthogonalization at indices $0\le t<\tau$ to generate $X^\tau$ and, if $s_{\min}(L_\tau)<K$, also at $t=\tau$ to generate $X^{\tau+1}$.
		
		\begin{proposition}[Hitting time under random initialization]\label{prop:startup}
			Suppose $\sigma>0$ and~\eqref{eq:window} holds. For each fixed $K>0$, there is a constant $C'>0$ such that the following holds for all sufficiently large $n$ (depending on $K$). With probability at least $1-C'/\scaleD$, the initialization lies in $\mathcal H$, all orthogonalizations required in the initial phase succeed, and
			\begin{equation}\label{eq:observable}
				\left\|L_t/h_t-H\right\|_F\le t/J\quad(0\le t\le\tau),\qquad
				\tau\le T,\qquad \tau_K\le\tau+1 .
			\end{equation}
			This probability bound holds for both the conditional Gaussian construction and the original GPM iteration~\eqref{eq:gpm}. In particular, under the joint law of the initialization and the observations,
			\begin{equation}\label{eq:startup-final}
				\mathbb P\{\tau_K>T+1\}\le C'/\scaleD .
			\end{equation}
		\end{proposition}
		
		\begin{proof}
			A union bound using Lemma~\ref{lem:init} and Proposition~\ref{prop:step} gives $\mathbb P(\mathcal E_{\rm grow}^c)\le C'/\scaleD$.
			Write $w=\sqrt{\log n}$. By~\eqref{eq:ht} and~\eqref{eq:7a}, $\log h_T=-\tfrac12 w^2+(T+1)\log\lambda+O(T)$. In particular, $a_t\ge\underline a$, $w\le T\le w+1$, and $\log\lambda\ge20qw$ give
			\begin{align*}
				\log h_T
				&\ge-\tfrac12 w^2+(T+1)\log\lambda+T\log\underline a\\
				&\ge (20q-\tfrac12)w^2-(w+1)|\log\underline a|\longrightarrow+\infty .
			\end{align*}
			Since $2\scaleD\eta=2\scaleD^{1-3q}\to0$, we eventually have $h_T>2\scaleD\eta$.
			Suppose that on $\mathcal E_{\rm grow}$ we have $\tau>T$. Lemma~\ref{lem:track} then ensures that the process has generated $X^T$, and~\eqref{eq:tracksize} gives
			$\eta<h_T/(2\scaleD)\le s_{\min}(L_T)\le\|L_T\|_F<\eta$, which is impossible.
			Thus $\tau\le T$, and Lemma~\ref{lem:cross} yields $\tau_K\le\tau+1$.
			
			To transfer the estimates to the original iteration, let $\mathcal D$ be the event that the initialization lies in $\mathcal H$, the bounds in~\eqref{eq:observable} hold, and all orthogonalizations required in the initial phase succeed. If $\tau>T$ or any required orthogonalization fails, then $\mathcal D$ does not occur.
			The initial state $X^0$ and the stopped record $B_0,\ldots,B_T$ determine $\mathcal D$. In the conditional Gaussian construction, $\mathcal E_{\rm grow}\subseteq\mathcal D$.
			By Lemma~\ref{lem:goe}, the stopped record and the initialization have the same joint law in the original GOE iteration and in the conditional Gaussian construction. Hence $\mathbb P(\mathcal D)\ge1-C'/\scaleD$ for the original iteration.
			The inclusion $\mathcal D\subseteq\{\tau_K\le T+1\}$ now gives~\eqref{eq:startup-final}.
		\end{proof}
		
		For sufficiently large $n$, $\eta<K$, so on the event in Proposition~\ref{prop:startup} we have $\tau\le\tau_K\le\tau+1$. Thus the second case of Step~1 can arise before $\tau_K$ only at $j=\tau$, and then $s_{\min}(L_{j+1})\ge K$.
		
		\Needspace{10\baselineskip}
		\section{Local convergence and global optimality}\label{sec:local}
		
		We return to the original coordinates and write $\mathcal F(X)=P(AX)$. The threshold in Step~1 of Section~\ref{sec:overview} measures alignment with $Z$. To show that the next iterate enters $\mathcal B_S$ in Step~2, we need a global optimizer $S$ close to $Z$ in orbit distance. For contraction in Step~3, we also need a uniform lower bound on the smallest singular values of the blocks of $AS$.
		
		We obtain both bounds from an auxiliary GPM sequence started at $Z$ and certify the global optimality of its limit $S$ by SDP duality. For the model in~\eqref{eq:model}, we use the leave-one-out argument developed by Zhong and Boumal~\cite[Theorems~15--17]{ZB18} for phase synchronization and adapted by Ling~\cite[Sections~4.1--4.3]{Ling22} to orthogonal group synchronization.
		
		\subsection{An auxiliary sequence initialized at the ground truth}\label{sub:aux}
		
		For the local analysis, assume $n\ge3$ and $0<\sigma\le c_{\rm loc}\sqrt{n/\log n}$, where the absolute constant $c_{\rm loc}>0$ satisfies the condition in Lemma~\ref{lem:loc-finite}. Section~\ref{sub:finish} verifies this bound and the stronger condition $\lambda\ge J^{10}$ of Section~\ref{sec:growth} under~\eqref{eq:range} for all sufficiently large $n$. Set
		\[
		\rho=\sigma\sqrt{\frac{\log n}{n}},\qquad
		\varepsilon_W=\sigma\|W\|_{\rm op}.
		\]
		Thus $\rho\le c_{\rm loc}$ and $\sigma/\sqrt n\le c_{\rm loc}/\sqrt{\log n}$.
		
		For $X\in\mathcal X$, define
		\[
		\mu(X)=s_{\min}(Z^\top X/n),\qquad
		\underline{s}(X)=\min_{1\le i\le n}s_{\min}((AX)_i).
		\]
		Each noiseless input block $Z_iZ^\top X$ has smallest singular value $n\mu(X)$. Along the GPM trajectory, $\mu(X^t)=\beta_t$ and $s_{\min}(L_t)=\lambda\mu(X^t)$.
		
		For perturbation bounds on the polar factor when both matrices have full rank, see~\cite{Li95}, \cite[Lemma~4.6]{Ling22}, and~\cite[Lemma~2.1]{GZ23}. Here only the reference matrix $B$ in Lemma~\ref{lem:loc-polar} needs to be nonsingular. The proof uses the optimality of a nearest orthogonal matrix, as in~\cite[Lemma~2]{LYS23}.
		
		\Needspace{9\baselineskip}
		\begin{lemma}[Projection bound with a nonsingular reference matrix]\label{lem:loc-polar}
			Let $B,B'$ be real square matrices of the same order, and let $U,V$ be their respective nearest orthogonal matrices, with ties broken arbitrarily. If $\delta>0$ satisfies $s_{\min}(B)\ge\delta$, then
			\begin{equation}\label{eq:loc-polar}
				\|V-U\|\le \frac{2}{\delta}\|B'-B\|.
			\end{equation}
		\end{lemma}
		\proofref{Lemma}{lem:loc-polar}{ap:align}
		
		If every reference block has smallest singular value at least $\delta$, we obtain the same bound for the blockwise projection by squaring~\eqref{eq:loc-polar}, summing over the blocks, and taking the square root. For any orthogonal matrix $Q$ of the same order, $VQ$ is a nearest orthogonal matrix to $B'Q$. This property suffices even when the chosen projection fails to be equivariant at singular matrices.
		
		The next estimates follow the optimal alignment argument of~\cite[Lemmas~4.4 and~4.5]{Ling22}. We keep the dependence on the orbit distances explicit and allow the cross-product matrix used for alignment to be singular.
		
		\Needspace{13\baselineskip}
		\begin{lemma}[One-step update and alignment error]\label{lem:loc-align}
			For any $X\in\mathcal X$, we have
			\begin{equation}\label{eq:loc-signal}
				\begin{aligned}
					d(\mathcal F(X),Z)&\le \frac{2\varepsilon_W\sqrt{3n}}{n\mu(X)}
					&&\text{if }\mu(X)>0,\\
					\mu(X)&\ge 1-\frac{d(X,Z)^2}{2n}
					&&\text{for all }X.
				\end{aligned}
			\end{equation}
			For $U,V\in\mathcal X$, choose an optimal alignment matrix and define the corresponding error by
			\[
			Q\in\underset{Q'\in O(3)}{\arg\min}\,\|VQ'-U\|,\qquad
			\Delta=VQ-U .
			\]
			Then $\|\Delta\|=d(U,V)$ and
			\begin{equation}\label{eq:loc-aligned}
				\|A\Delta\|
				\le \bigl[\sqrt n\bigl(d(U,Z)+d(U,V)/2\bigr)+\varepsilon_W\bigr]\,d(U,V).
			\end{equation}
		\end{lemma}
		\proofref{Lemma}{lem:loc-align}{ap:align}
		
		\subsubsection*{The auxiliary GPM sequence and the leave-one-out sequences}
		Following Ling~\cite[Section~4.3]{Ling22}, we define the auxiliary GPM sequence
		\[
		U^0=Z,\qquad U^{t+1}=\mathcal F(U^t),\qquad t\ge0 .
		\]
		Let $W_{i:}$ denote the $i$th block row of $W$. To bound $W_{i:}U^t$, we compare $U^t$ with an iterate independent of $W_{i:}$.
		
		For $1\le i\le n$, let $\Pi^{(i)}$ be the orthogonal projection of $\mathbb R^{3n}$ onto the $i$th three-dimensional coordinate block. Following~\cite[Eq.~(4.5)]{Ling22}, we set the $i$th block row and column of $W$ to zero and define
		\[
		W^{(i)}=(I-\Pi^{(i)})W(I-\Pi^{(i)}),\qquad A^{(i)}=ZZ^\top+\sigma W^{(i)} .
		\]
		The corresponding leave-one-out sequence is given by
		\[
		V^{0,i}=Z,\qquad V^{t+1,i}=P(A^{(i)}V^{t,i}),\qquad t\ge0 .
		\]
		The matrices $W^{(i)}$ and $W_{i:}$ depend on disjoint sets of scalar entries on or above the diagonal. Thus, for each fixed $i$, the entire sequence $(V^{t,i})_{t\ge0}$ is independent of $W_{i:}$.
		
		The next estimate adapts Ling's finite-step noise bound~\cite[Lemma~4.11]{Ling22} to the GOE normalization, for which the scalar diagonal entries have variance~$2$.
		
		\begin{lemma}[Spectral norm and leave-one-out noise bounds]\label{lem:loc-noise}
			Let $C_w,C_1>0$ be fixed constants satisfying
			\[
			C_w^2/16>3\log 9,\qquad C_1^2/18>2.
			\]
			Set $\nu=C_1^2/18-2$ and let $\mathcal E_{\rm loc}$ be the event that both of the following bounds hold.
			\begin{equation}\label{eq:loc-events}
				\|W\|_{\rm op}\le C_w\sqrt n,\qquad
				\max_{\substack{1\le i\le n\\0\le t\le n}}\|W_{i:}V^{t,i}\|
				\le C_1\sqrt{n\log n}.
			\end{equation}
			Then for each fixed $Z$ and $\sigma$,
			\[
			\mathbb P(\mathcal E_{\rm loc}^c)
			\le 2e^{-(C_w^2/16-3\log 9)n}
			+18n(n+1)n^{-C_1^2 n/[18(n+1)]}
			=O(n^{-\nu}).
			\]
		\end{lemma}
		\proofref{Lemma}{lem:loc-noise}{ap:noise}
		
		\subsubsection*{Input singular values and convergence of the auxiliary GPM sequence}
		We work on the event $\mathcal E_{\rm loc}$ for the given $Z$ and $\sigma$. The estimates below hold for all sufficiently large $n$, uniformly over $Z\in\mathcal X$ and noise levels with $0<\rho\le c_{\rm loc}$. Set
		\[
		C_0=4\sqrt3\,C_w.
		\]
		Since $\|W^{(i)}\|_{\rm op}\le\|W\|_{\rm op}$, Lemma~\ref{lem:loc-align} gives~\eqref{eq:loc-signal} for both $U^t$ and $V^{t,i}$. If the current state $X$ satisfies $d(X,Z)\le C_0\sigma$, then
		\[
		\mu(X)\ge1-\frac{C_0^2\sigma^2}{2n}\ge\frac12 .
		\]
		After one step, the distance to $[Z]$ is at most $4\varepsilon_W\sqrt{3n}/n\le C_0\sigma$. Since both sequences start at $Z$, induction gives, for every $t\ge0$,
		\begin{equation}\label{eq:loc-tube}
			d(U^t,Z)\le C_0\sigma,\qquad d(V^{t,i},Z)\le C_0\sigma\quad(1\le i\le n).
		\end{equation}
		
		Let $\underline{s}_t^U$ denote the minimum of $s_{\min}((AU^t)_i)$ over $i$ and $d_t^{(i)}$ the orbit distance from $U^t$ to $V^{t,i}$. Thus, for $t\ge0$,
		\[
		\underline{s}_t^U=\underline{s}(U^t),\qquad d_t^{(i)}=d(U^t,V^{t,i}).
		\]
		Fix constants $\theta_-,\theta_+$ with
		\[
		\tfrac12<\theta_-<\theta_+<1 .
		\]
		\Needspace{10\baselineskip}
		The finite-step bound below follows the approach of~\cite[Lemmas~4.7 and~4.13]{Ling22}.
		\begin{lemma}[Finite-step lower bound on block singular values]\label{lem:loc-finite}
			Suppose that the constant $c_{\rm loc}$ in the noise bound satisfies $C_1c_{\rm loc}<(1-\theta_+)/2$. Let
			\[
			C_3=\frac{2(C_1+\sqrt3\,C_w)}{\theta_+},\qquad C_2=2C_3 .
			\]
			Then on $\mathcal E_{\rm loc}$,
			\begin{equation}\label{eq:loc-finite}
				\max_{1\le i\le n} d_t^{(i)}\le C_2\rho,\qquad
				\underline{s}_t^U\ge\theta_+ n\qquad(0\le t\le n).
			\end{equation}
		\end{lemma}
		\proofref{Lemma}{lem:loc-finite}{ap:finite}
		
		\Needspace{10\baselineskip}
		The gap $\theta_+-\theta_-$ allows us to extend the lower bound on $\underline{s}_t^U$ to all times at level $\theta_- n$. For related arguments, see~\cite[Theorem~17]{ZB18} and~\cite[Lemma~4.14]{Ling22}.
		
		\begin{lemma}[Convergence of the auxiliary GPM sequence]\label{lem:loc-fixed}
			Assume the hypotheses of Lemma~\ref{lem:loc-finite} and suppose that $\mathcal E_{\rm loc}$ holds. Then for every $t\ge0$ we have $\underline{s}_t^U\ge\theta_- n$. Moreover, $U^t$ converges to some $S\in\mathcal X$ satisfying
			\begin{equation}\label{eq:loc-fixed}
				\mathcal F(S)=S,\qquad \underline{s}(S)\ge\theta_- n,\qquad d(S,Z)\le C_0\sigma .
			\end{equation}
		\end{lemma}
		\proofref{Lemma}{lem:loc-fixed}{ap:fixed}
		
		\subsection{Global optimality of the auxiliary limit}
		
		We apply Ling's dual certificate argument~\cite[Theorems~4.1 and~4.2]{Ling22} to the fixed point obtained in Lemma~\ref{lem:loc-fixed}.
		
		\begin{lemma}[Global optimality of the auxiliary limit]\label{lem:loc-cert}
			Under the hypotheses of Lemma~\ref{lem:loc-finite}, suppose that $\mathcal E_{\rm loc}$ holds.
			If $S\in\mathcal X$ satisfies~\eqref{eq:loc-fixed}, then $SS^\top$ solves~\eqref{eq:sdp} and $S$ is a global maximizer of~\eqref{eq:problem}.
		\end{lemma}
		
		\begin{proof}
			Define the block diagonal matrix $\Lambda$ by $\Lambda_{ii}=(AS)_iS_i^\top$. Since $S_i=P((AS)_i)$ and $\underline{s}(S)\ge\theta_- n$, the polar decomposition gives
			\[
			\Lambda_{ii}=\bigl((AS)_i(AS)_i^\top\bigr)^{1/2}\succeq\theta_- n I_3,
			\qquad (\Lambda-A)S=0.
			\]
			Choose $\widehat Z\in[Z]$ such that $\|\widehat Z-S\|=d(S,Z)$. For $v\perp\operatorname{col}S$,
			$\|Z^\top v\|=\|(\widehat Z-S)^\top v\|\le d(S,Z)\|v\|$. Hence
			\[
			v^\top(\Lambda-A)v\ge\bigl(\theta_- n-d(S,Z)^2-\varepsilon_W\bigr)\|v\|^2\ge0
			\]
			for all sufficiently large $n$, since $d(S,Z)^2\le C_0^2\sigma^2=o(n)$ and $\varepsilon_W=o(n)$. The symmetric matrix $\Lambda-A$ vanishes on $\operatorname{col}S$, so $\Lambda-A\succeq0$.
			Every feasible $Y$ in~\eqref{eq:sdp} therefore satisfies
			\[
			\langle A,Y\rangle_F\le\langle\Lambda,Y\rangle_F
			=\operatorname{tr}\Lambda=\langle A,SS^\top\rangle_F,
			\]
			where the last equality follows from $\Lambda S=AS$ and $S_iS_i^\top=I_3$. Thus $SS^\top$ attains the SDP bound, proving both claims.
		\end{proof}
		
		On the event where Lemma~\ref{lem:optimal-orbit} also applies, $[S]$ is the full set of global maximizers of~\eqref{eq:problem}.
		
		\Needspace{11\baselineskip}
		\subsection{Entry into the contraction neighborhood and convergence}
		
		Under the hypotheses of Lemma~\ref{lem:loc-finite}, suppose $\mathcal E_{\rm loc}$ holds. Let $S$ be the limit in Lemma~\ref{lem:loc-fixed}. By Lemma~\ref{lem:loc-cert}, $S$ is a global maximizer of~\eqref{eq:problem}. For any $X^0\in\mathcal X$, let $\tau_{\rm ball}$ denote the first time the iterates of~\eqref{eq:gpm} enter the neighborhood from Section~\ref{sec:overview}. Thus
		\[
		\mathcal B_S=\{X\in\mathcal X:d(X,S)\le\sqrt n/4\},\qquad
		\tau_{\rm ball}=\inf\{t\ge0:X^t\in\mathcal B_S\},
		\]
		with the convention $\inf\varnothing=+\infty$. For fixed $K>0$, recall from~\eqref{eq:threshold-K} that $\tau_K$ is the first time $s_{\min}(L_t)=\lambda\mu(X^t)$ reaches $K$.
		
		Ling's contraction estimate~\cite[Lemma~4.8]{Ling22} imposes bounds on the orbit distance and the blockwise noise products at both points. Here we need a blockwise singular value lower bound only at $S$. For $X^t$, membership in $\mathcal B_S$ suffices.
		
		\Needspace{13\baselineskip}
		\begin{proposition}[Hitting time and local convergence]\label{prop:loc-entry}
			Under the assumptions of Lemma~\ref{lem:loc-finite}, fix $K\ge16\sqrt3\,C_w$. On $\mathcal E_{\rm loc}$, the iterates from any initial point satisfy
			\begin{equation}\label{eq:loc-times}
				\tau_{\rm ball}\le\tau_K+1.
			\end{equation}
			If $X^t\in\mathcal B_S$, then
			\begin{equation}\label{eq:loc-contract}
				d(X^{t+1},S)\le\tfrac12d(X^t,S),\qquad
				\|X^{t+1}-X^t\|\le\tfrac32d(X^t,S).
			\end{equation}
			If $\tau_{\rm ball}<\infty$, then there exists $Q_\infty\in O(3)$ such that $X^t\to SQ_\infty$.
		\end{proposition}
		
		\begin{proof}
			Suppose that for some $k\ge0$ we have $\lambda\mu(X^k)\ge K$. Then~\eqref{eq:loc-signal} and $\varepsilon_W\le C_w n/\lambda$ give
			\[
			d(X^{k+1},Z)\le\frac{2C_w\sqrt{3n}}{\lambda\mu(X^k)}
			\le\frac{\sqrt n}{8}.
			\]
			Since $d(S,Z)\le C_0\sigma=o(\sqrt n)$, the triangle inequality gives $X^{k+1}\in\mathcal B_S$. If $\tau_K<\infty$, taking $k=\tau_K$ proves~\eqref{eq:loc-times}. If $\tau_K=\infty$, the inequality is automatic.
			
			To prove contraction, fix $X\in\mathcal B_S$ and choose $Q\in O(3)$ so that $\|X-SQ\|=d(X,S)$. Since every $(AS)_i$ is nonsingular, $\mathcal F(SQ)=SQ$ and $\underline{s}(SQ)=\underline{s}(S)\ge\theta_- n$. The identity matrix is an optimal alignment of $X$ with $SQ$. Applying Lemma~\ref{lem:loc-polar} blockwise with reference blocks $(ASQ)_i$ and using~\eqref{eq:loc-aligned}, we obtain
			\[
			\begin{aligned}
				\|\mathcal F(X)-SQ\|
				&\le\frac{2}{\theta_- n}\|A(X-SQ)\|\\
				&\le\frac{2}{\theta_-}
				\left(\frac{d(S,Z)}{\sqrt n}+\frac{d(X,S)}{2\sqrt n}+\frac{\varepsilon_W}{n}\right)d(X,S)\\
				&\le\tfrac12d(X,S).
			\end{aligned}
			\]
			For the last inequality, recall that $\theta_->1/2$, so the coefficient is at most $2(1/8+o(1))/\theta_-<1/2$. The bounds $d(\mathcal F(X),S)\le\|\mathcal F(X)-SQ\|$ and
			\[
			\|\mathcal F(X)-X\|\le\|\mathcal F(X)-SQ\|+\|SQ-X\|\le\tfrac32d(X,S)
			\]
			give~\eqref{eq:loc-contract}. If $\tau_{\rm ball}<\infty$, set $r=\tau_{\rm ball}$. Contraction keeps all subsequent iterates in $\mathcal B_S$. Summing the step lengths gives, for $t\ge r$,
			\[
			\sum_{j\ge t}\|X^{j+1}-X^j\|\le3d(X^t,S)\le 3\cdot2^{r-t}d(X^r,S).
			\]
			Thus $X^t$ converges. Since the orbit distance tends to zero, the limit lies in the closed set $[S]$.
		\end{proof}
		
		\Needspace{9\baselineskip}
		\subsection{Proof of Theorem~A}\label{sub:finish}
		\begin{proof}
			First suppose that $\sigma>0$.
			
			\smallskip\noindent
			\textup{(1)}\enspace Following Lemma~\ref{lem:moment}, Proposition~\ref{prop:gamma}, and~\eqref{eq:unified-J}, we set
			\[
			B_y=6,\qquad \underline a=\frac{1}{3B_y},\qquad
			\alpha=\frac{1}{\sqrt3\,\underline a},\qquad q=16+4\log\alpha,\qquad C_*=20q.
			\]
			This determines $J=\scaleD^q$ and $\eta=J^{-3}$ for the initial phase.
			For the local analysis, fix constants $C_w,C_1$ satisfying the hypotheses of Lemma~\ref{lem:loc-noise} and thresholds satisfying $1/2<\theta_-<\theta_+<1$. For example, we may take
			\[
			C_w=20,\qquad C_1=30,\qquad \theta_-=4/5,\qquad\theta_+=9/10 .
			\]
			To meet the conditions of Lemma~\ref{lem:loc-finite} and Proposition~\ref{prop:loc-entry}, set
			\[
			C_0=4\sqrt3\,C_w,\quad C_3=\frac{2(C_1+\sqrt3\,C_w)}{\theta_+},\quad
			C_2=2C_3,\quad c_{\rm loc}=\frac{1-\theta_+}{4C_1},\quad K=16\sqrt3\,C_w .
			\]
			In particular, $C_1c_{\rm loc}<(1-\theta_+)/2$. Since Proposition~\ref{prop:startup} holds for every fixed $K>0$, it applies to this choice.
			
			For positive noise levels satisfying~\eqref{eq:range}, the identities $\ell_n=2\sqrt{\log n}$ and $\scaleD=e^{\ell_n}$ give
			\[
			\lambda\ge e^{C_*\sqrt{\log n}}=J^{10},\qquad
			\rho=\sigma\sqrt{\frac{\log n}{n}}\le
			\sqrt{\log n}\,e^{-C_*\sqrt{\log n}}\longrightarrow0 .
			\]
			Thus for all sufficiently large $n$, we meet the size requirement of Proposition~\ref{prop:startup}, which depends on $K$, as well as the bound $\rho\le c_{\rm loc}$ and all other conditions for the local analysis. With $K$ fixed, we may choose the minimum problem size independently of $Z$ and uniformly over $\sigma$ in the stated range.
			
			Define
			\[
			\mathcal E_{\rm start}=\{\tau_K\le T+1\},\qquad
			\mathcal E=\mathcal E_{\rm start}\cap\mathcal E_{\rm loc}.
			\]
			
			\smallskip\noindent
			\textup{(2)}\enspace On the full sample space, define
			\[
			S=\begin{cases}
				\lim_{t\to\infty}U^t & \text{on }\mathcal E_{\rm loc},\\
				Z & \text{on }\mathcal E_{\rm loc}^c.
			\end{cases}
			\]
			On $\mathcal E_{\rm loc}$, Lemmas~\ref{lem:loc-fixed} and~\ref{lem:loc-cert} show that $S$ is a global maximizer of~\eqref{eq:problem}. For fixed $Z$ and $\sigma>0$, we have $W=(A-ZZ^\top)/\sigma$. By the definitions of $U^t$ and $V^{t,i}$, both $\mathcal E_{\rm loc}$ and $S$ are therefore measurable with respect to $\sigma(A)$.
			
			Since $P$ is Borel measurable, each $X^j$ is measurable with respect to $\sigma(A,X^0)$. The identity $\mathcal E_{\rm start}=\bigcup_{j=0}^{T+1}\{s_{\min}(L_j)\ge K\}$ shows that $\mathcal E$ belongs to the same $\sigma$-algebra. With $S$ chosen as above, the hitting time $\tau_{\rm ball}$ is measurable as well. Indeed, by continuity of $d$, for every integer $m\ge0$,
			\[
			\{\tau_{\rm ball}\le m\}
			=\bigcup_{j=0}^{m}\{d(X^j,S)\le\sqrt n/4\}\in\sigma(A,X^0).
			\]
			
			\smallskip\noindent
			\textup{(3)}\enspace Proposition~\ref{prop:loc-entry} holds on $\mathcal E_{\rm loc}$ for every initial point, hence also for the Haar initialization. On $\mathcal E$, we obtain
			\[
			s=\tau_{\rm ball}\le\tau_K+1\le T+2,\qquad d(X^s,S)\le\sqrt n/4.
			\]
			The contraction in~\eqref{eq:loc-contract} holds for every $t\ge s$, proving part~\textup{(i)}. Proposition~\ref{prop:loc-entry} also gives $X^\infty=\lim_{t\to\infty}X^t\in[S]$. For part~\textup{(ii)}, since $S^\top S=nI_3$, we may take
			\[
			Q_\infty=\frac1n S^\top X^\infty\in O(3),\qquad SQ_\infty=X^\infty .
			\]
			On $\mathcal E^c$, set $s=0$ and $Q_\infty=I_3$. A sequence of measurable functions has a measurable limit on its event of convergence, so these choices of $s,Q_\infty$ are measurable with respect to $\sigma(A,X^0)$.
			
			Both conclusions hold on $\mathcal E$. A union bound using~\eqref{eq:startup-final} and Lemma~\ref{lem:loc-noise} gives
			\begin{equation}\label{eq:budget}
				\begin{aligned}
					\mathbb P\big((\mathcal E_{\rm start}\cap\mathcal E_{\rm loc})^c\big)
					&\le C'/\scaleD+2e^{-(C_w^2/16-3\log9)n}
					+18n(n+1)n^{-C_1^2n/[18(n+1)]}\\
					&\le C'e^{-\ell_n}+O(n^{-\nu})\le Ce^{-2\sqrt{\log n}},
				\end{aligned}
			\end{equation}
			since $\nu=C_1^2/18-2>0$ is fixed and $n^{-\nu}=o(e^{-\ell_n})$.
			
			If $\sigma=0$, then $H$ is invertible almost surely by Lemma~\ref{lem:init}. On this event, $AX^0=\sqrt n\,ZH$ gives
			\[
			X^1=ZP(H),\qquad X^2=P(nZP(H))=X^1 .
			\]
			Since $Z$ attains zero loss in~\eqref{eq:ls}, it is a global maximizer of~\eqref{eq:problem}. Taking $S=Z$, $s=1$, and $Q_\infty=P(H)$ gives $d(X^t,S)=0$ and $X^t=SQ_\infty$ for all $t\ge1$, proving both parts almost surely.
		\end{proof}
		
		\Needspace{11\baselineskip}
		\section{Numerical experiments}\label{sec:experiments}
		
		In this section, we provide several numerical experiments. We illustrate GPM behavior at several problem sizes and compare Haar and spectral initialization on the same observations.

		\subsection{Paired trials and stopping rules}
		We set $Z_i=I_3$ in~\eqref{eq:model} and vary $n$ and the normalized noise level $u=\sigma/\sqrt n$ over the grid
		\[
		n\in\{100,200,\ldots,800\},\qquad
		u\in\{0,0.10,0.12,\ldots,0.38\}.
		\]
		For each $n$ we draw $50$ independent pairs $(W,X^0)$ and reuse them across noise levels. For trial $r$ ($0\le r<50$), we use the NumPy seed sequence $(93003,n,r)$ to spawn two independent streams, one for the GOE matrix $W$ and one for the independent Haar blocks of $X^0$. Let the columns of $V$ be orthonormal eigenvectors for the three largest eigenvalues of $A$. We run~\eqref{eq:gpm} on each $A$ from $X^0$ and from the spectral initializer $P(\sqrt n\,V)$.

        We adopt the following stopping criteria. The iteration terminates after $1{,}000$ steps or as soon as either of the following conditions holds for all $j=t-7,\ldots,t$ with respect to both distances $\|X-Y\|_F/\sqrt{3n}$ and $d(X,Y)/\sqrt{3n}$.
        \begin{enumerate}[label=\textup{(\roman*)},leftmargin=2.4em,itemsep=.25em]
            \item \emph{Fixed-point criterion} ($t\ge8$). The distances from $X^j$ to both $X^{j-1}$ and $X^{t-8}$ are at most $10^{-9}$.
            \item \emph{Two-cycle criterion} ($t\ge9$). The distance from $X^j$ to $X^{j-1}$ is at least $10^{-5}$, while its distances to both $X^{j-2}$ and the iterate among $X^{t-9},X^{t-8}$ whose index has the same parity as $j$ are at most $10^{-9}$.
        \end{enumerate}
        A run is classified as numerically converged if and only if it satisfies criterion~\textup{(i)} and the final iterate $X=X^t$ satisfies $\|\mathcal F(X)-X\|_F/\sqrt{3n}\le10^{-9}$. All other runs are classified as unsuccessful.
		
		\subsection{A numerical certificate for the optimality gap}
		The stopping tests assess stability. We bound the optimality gap separately. Let $f(X)=\operatorname{tr}(X^\top AX)$ and let $f_\star$ be the maximum in~\eqref{eq:problem}. Projecting the final iterate gives a feasible point $\widehat X=P(X)$ with $f(\widehat X)\le f_\star$. For the dual upper bound we follow Lemma~\ref{lem:loc-cert} and set
		\[
		D_i=\tfrac12\bigl((AX)_iX_i^\top+X_i(AX)_i^\top\bigr),\qquad
		D=\operatorname{diag}(D_1,\ldots,D_n).
		\]
		If $D+hI_{3n}-A\succeq0$, then the constraints $Y_{ii}=I_3$ imply that every $Y$ feasible for~\eqref{eq:sdp} satisfies
		\[
		\langle A,Y\rangle_F
		\le\langle D+hI_{3n},Y\rangle_F=\operatorname{tr}D+3nh .
		\]
		Since $Y=XX^\top$ is feasible for every $X\in\mathcal X$, we obtain $f_\star\le\operatorname{tr}D+3nh$.
		
		To choose $h$, we use an estimate of the smallest eigenvalue, when available, to select a trial shift $a\ge0$. For an approximate Cholesky factor $R$ of $D+aI_{3n}-A$, let $\delta$ bound $\|D+aI_{3n}-A-RR^\top\|_{\rm op}$ from above. Then $D+aI_{3n}-A\succeq RR^\top-\delta I_{3n}$, so $h=a+\delta$ is valid. An upper bound on $\|D-A\|_{\rm op}$ is always a valid shift. We take the smaller bound when both are available.
		
		We use the residuals $X_i^\top X_i-I_3$ to bound the effect of projection on the objective. For the Cholesky residual norm we use the larger of the maximum absolute row and column sums.
		
		In double precision, we allow for roundoff in dot products and sums of length $k$ using $(k+4)\epsilon/(1-(k+4)\epsilon)$ with $\epsilon=2^{-52}$. Moving each corrected endpoint outward by one floating-point step gives $L\le f(\widehat X)$ and $U\ge f_\star$. Thus
		\[
		0\le \frac{f_\star-f(\widehat X)}{3n^2}\le \frac{U-L}{3n^2}.
		\]
		A run is a \emph{certified success} if and only if it converges numerically and \mbox{$(U-L)/(3n^2)\le10^{-8}$}. A run that fails certification may still attain the prescribed objective accuracy.
		
		\subsection{Certified success rates and noise thresholds}
		Fix $n$ and an initialization scheme. Let $\mathcal G_n$ be the grid of tested noise levels $\sigma$ and $\widehat p_n(\sigma)$ the fraction of certified successes among the $50$ trials at each level. The empirical $95\%$ threshold for certified success is
		\[
		\widehat{\sigma}_{95}
		=\max\Bigl\{s\in\mathcal G_n:\
		\min_{\sigma\in\mathcal G_n\cap[0,s]}\widehat p_n(\sigma)\ge0.95\Bigr\},
		\]
		so at least $48$ of the $50$ trials must be certified at every tested level from zero through $\widehat{\sigma}_{95}$. We do not interpolate between grid points.
		
		\begin{figure}[htbp]
			\centering
			\includegraphics[width=\linewidth]{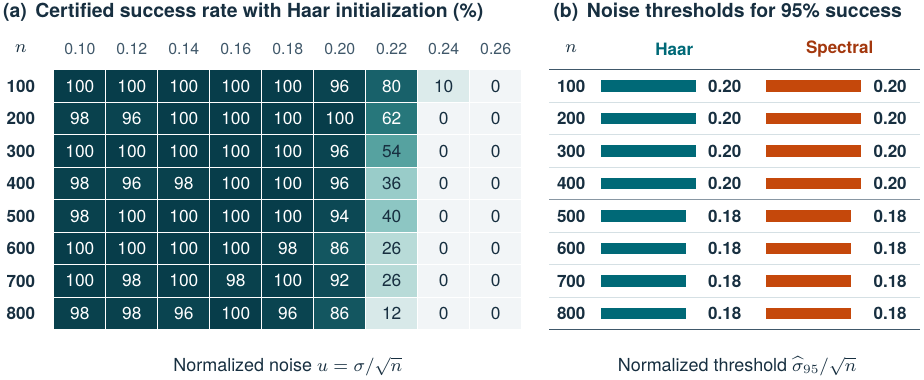}
			\caption{Certified success of the GPM. (a) Success rates for Haar initialization at normalized noise levels $u=\sigma/\sqrt n$. The omitted rates are $100\%$ at $u=0$ and $0\%$ at all tested $u\ge0.28$. (b)~For each initialization, the threshold is the largest $u$ with at least $48$ certified successes in $50$ trials at every tested level from zero through $u$. Both columns use the same scale. For example, at $n=500$ the Haar success rate drops from $100\%$ at $u=0.18$ to $94\%$ at $u=0.20$, giving a threshold of $0.18$.}
			\label{fig:certified}
		\end{figure}
		
		With Haar initialization independent of the observations, the unmodified GPM achieved certified success in at least $96\%$ of the trials for each of the $40$ combinations of eight problem sizes and five noise levels $u=0.10,0.12,\ldots,0.18$ in Figure~\ref{fig:certified}(a).
		
		For both initializations, multiplying the normalized thresholds in Figure~\ref{fig:certified}(b) by $\sqrt n$ gives \mbox{$\widehat{\sigma}_{95}=0.20\sqrt n$} for $n=100,200,300,400$ and \mbox{$\widehat{\sigma}_{95}=0.18\sqrt n$} for $n=500,600,700,800$. At $u=0.20,0.22,0.24$, the certification outcomes agreed in all $1200$ paired trials. Thus replacing spectral initialization by Haar initialization left the empirical $95\%$ threshold unchanged at all eight sizes on this grid. The underlying success probabilities may still differ.
		
		\subsection{Running time}\label{sec:timing}
\begin{figure}[!ht]
			\centering
			\includegraphics[width=.94\linewidth]{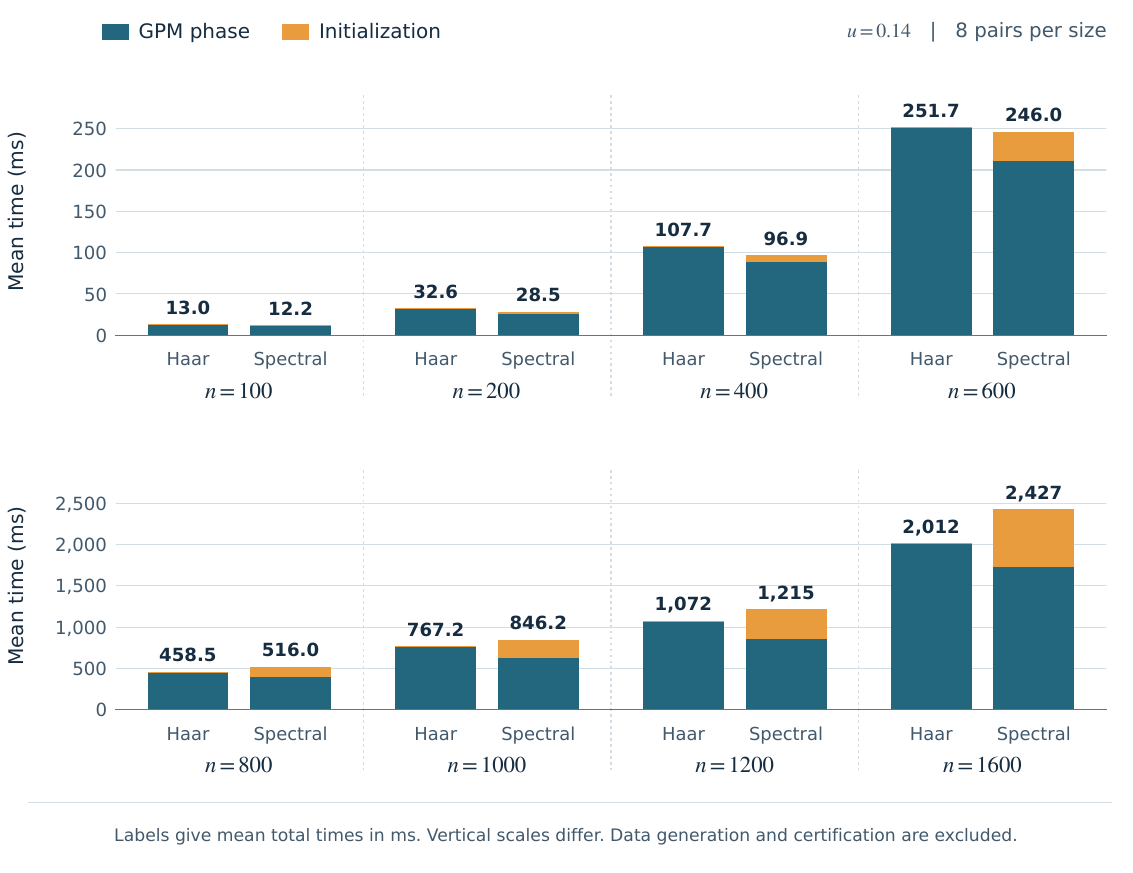}
			\caption{Mean time spent on initialization and subsequent GPM iterations at $u=0.14$. The cost of Haar initialization is barely visible at these scales.}
			\label{fig:timing}
		\end{figure}

		We next examine whether omitting the spectral step saves enough time to offset the cost of additional GPM iterations. At $u=0.14$, we used eight paired trials ($r=12,\ldots,19$) at each size in Figure~\ref{fig:timing}, with the same seed convention and stopping rules as above. We generated the Haar blocks by batched QR factorization of independent Gaussian matrices, choosing the signs so that $R$ had positive diagonal entries. For spectral initialization, we used the Lanczos method (\texttt{eigsh} in SciPy, tolerance $10^{-10}$) to compute only the three eigenvectors corresponding to the largest eigenvalues of $A$.

		We timed both methods twice on each observation matrix, reversing their order on the second pass. All timings used one BLAS thread on an AMD Ryzen~5 5600X processor. We averaged the two measurements for each method before averaging over the eight trials. Total time includes initialization, GPM iterations, and the stopping and residual checks. We excluded data generation and certification. Both methods converged numerically in all $64$ trials. All $64$ spectral runs and $63$ Haar runs passed the certificate test. The comparison includes all trials.

		\Needspace{7\baselineskip}
		With spectral initialization, the GPM took fewer iterations on average at every size. This led to shorter mean total times at $n=100,200,400,600$. At $n=800,1000,1200,1600$, omitting the spectral step more than offset the cost of the extra iterations, reducing mean total time by $11.1\%$, $9.3\%$, $11.7\%$, and $17.1\%$, respectively. At $n=1600$, for example, Haar initialization saved $693$~ms on average, while the additional iterations cost $278$~ms.

		\Needspace{14\baselineskip}
		
		\section{Conclusions and future work}\label{sec:conclusion}
		
		Does the GPM converge with high probability to a global least-squares solution from independent Haar initialization? Theorem~\ref{thm:A} answers this question affirmatively for $O(3)$ synchronization with complete observations and GOE noise satisfying $0\le \sigma_n\le \sqrt n\,\exp(-C_*\sqrt{\log n})$. The key of the proof is to track the smallest singular value of the overlap matrix to quantify alignment with the ground truth in all three directions. Within $\lceil\sqrt{\log n}\rceil+2$ steps, the iterates enter a contraction neighborhood of a globally optimal orbit. The distance to the orbit then decreases by at least half at each step, and the iterates converge to a single point on the orbit.

		The upper endpoint of this noise range grows faster than $n^{1/2-\varepsilon}$ for every fixed $\varepsilon>0$ but is $o(\sqrt{n/\log n})$. Our next goal is to prove global convergence from independent Haar initialization at the noise scale $\sqrt{n/\log n}$ attained with spectral initialization~\cite{Ling22}.

		We also aim to extend the analysis to rotations in $SO(3)$, rigid motions in $SE(3)$~\cite{Rosen19}, and orthogonal matrices in $O(d)$ for general $d$. For incomplete observations~\cite{ZWS21}, a further question is how the connectivity of the observation graph affects convergence from a random start.

        \par\medskip
        \noindent\textbf{Acknowledgment.}\space Generative artificial intelligence tools were used to assist in the exploratory development, checking, and exposition of mathematical proofs, as well as the implementation of numerical experiments. The authors independently verified, critically assessed, and revised all arguments, and retain full responsibility for the mathematical content and the final manuscript.

		\Needspace{16\baselineskip}
		\appendix
		
		\section{Choice of projection and the single-node reference process}\label{ap:ref}
		\subsection{A measurable selection for projection onto the orthogonal group}\label{ap:polar}
		The singular value decomposition solves the orthogonal Procrustes problem~\cite{Sch66}. Write $B=U\operatorname{diag}(s_1,s_2,s_3)V^\top$, where $s_j=s_j(B)$. For every $D\in O(3)$,
		\[
		\langle B,D\rangle_F=\sum_j s_j(U^\top DV)_{jj}\le\sum_j s_j=\|B\|_* .
		\]
		Equality holds at $D=UV^\top$. For nonsingular $B$, equality forces $U^\top DV=I$, so the projection is unique. In this case, for every $a>0$ and all $U_1,V_1\in O(3)$,
		\[
		P(B)=B(B^\top B)^{-1/2},\qquad P(aU_1BV_1^\top)=U_1P(B)V_1^\top .
		\]
		For singular $B$, the set of maximizers remains equivariant, although a particular selection need not be. To make a measurable choice, order the eigenspaces of $B^\top B$ by decreasing eigenvalue. In each eigenspace, apply Gram--Schmidt to the projections of the standard basis vectors in their usual order, discarding zero residuals. This yields the right singular vectors $v_j$. For $s_j>0$, set $u_j=Bv_j/s_j$. Choose the remaining left singular vectors in the orthogonal complement by the same rule. For each fixed pattern of eigenvalue multiplicities, interpolation at the distinct eigenvalues expresses the spectral projectors as polynomials in the matrix. The selection is therefore measurable.
		
		\subsection{Conditional law and second moment of the reference input}\label{ap:moment}
		\begingroup
		\renewcommand{\proofname}{Proof of Lemma~\ref{lem:moment}}
		\begin{proof}
			Initially, $q_0^\top q_0=I$. Suppose $\mathbb E(q_j^\top q_\ell)=\mathbf1_{\{j=\ell\}}I$ for all $j,\ell<k$, where $1\le k\le t$. Expanding $v_k$ and using $x_k^\top x_k=I$ gives
			\[
			\mathbb E(q_j^\top v_k)=0\quad(j<k),\qquad
			r_{kk}^2=\mathbb E(v_k^\top v_k)=I-\sum_{j<k}r_{jk}^\top r_{jk}.
			\]
			The second identity also holds for $k=0$. Since $q_k=v_kr_{kk}^{-1}$, induction gives the orthogonality relations for all $j,\ell\le t$.
			
			For $U,V\in O(3)$, the simultaneous transformation $D\mapsto UDV^\top$ preserves the joint law of $x_0$ and all $g_j$. For square-integrable equivariant matrix functions $D_1,D_2$ of these inputs, $C_{12}=\mathbb E(D_1^\top D_2)$ thus satisfies $C_{12}=VC_{12}V^\top$. Diagonal sign changes force $C_{12}$ to be diagonal, and permutations force its diagonal entries to agree.
			
			We argue by induction from $x_0$. Suppose $x_k$ and all $q_j,b_j$ with $j<k$ are equivariant, where $0\le k\le t$. Then the $r_{jk}$ for $j<k$ are scalar multiples of $I$. The formula for $r_{kk}^2$ and $r_{kk}\succ0$ give $r_{kk}=\gamma_k I$ with $0<\gamma_k\le1$. Hence $q_k$ is equivariant, each $d_{jk}$ is a scalar multiple of $I$, and $b_k,y_k$ are equivariant. In~\eqref{eq:5}, all terms in $y_k$ except $g_kr_{kk}$ are $\mathscr A_k$-measurable, so $y_k=m_k+\gamma_k g_k$. Independence of $g_k$ from $\mathscr A_k$ gives a conditional density for $y_k$, hence almost sure nonsingularity. Uniqueness of the projection makes $x_{k+1}$ almost surely equivariant, completing the induction.
			
			For the second-moment bound, let $\mathcal H_2$ be the Hilbert space of square-integrable three-dimensional random vectors with inner product $\langle u,v\rangle_{\mathcal H_2}=\mathbb E(u^\top v)$. For a block vector $z=(z_0^\top,\ldots,z_t^\top)^\top$ with $z_j\in\mathbb R^3$, define three linear operators from $\mathbb R^{3(t+1)}$ to $\mathcal H_2$ by
			\[
			T_qz=\sum_{j\le t}q_jz_j,\qquad
			T_gz=\sum_{j\le t}g_jz_j,\qquad
			T_bz=\sum_{j\le t}b_jz_j .
			\]
			Here $*$ denotes the adjoint. Orthogonality and the Gaussian second moments give $T_q^*T_q=I$ and $T_g^*T_g=3I$. The $(j,k)$ block $\mathbb E(g_j^\top q_k)$ of $T_g^*T_q$ equals $d_{jk}$ for $j<k$ and vanishes for $j\ge k$ by $\mathscr A_k$-measurability of $q_k$. Hence
			\[
			T_b=T_g+T_qT_g^*T_q,\qquad
			\|T_b\|_{\rm op}\le \|T_g\|_{\rm op}(1+\|T_q\|_{\rm op}^2)=2\sqrt3 .
			\]
			Stack $r_{0t},\ldots,r_{tt}$ vertically to form $r$. The identity for $r_{tt}^2$ gives $r^\top r=I$. For $\ell=1,2,3$, we have $y_te_\ell=T_b r e_\ell$. Applying the operator bound to each column yields
			\[
			\mathbb E\|y_t\|_F^2
			=\sum_{\ell=1}^3\|T_b r e_\ell\|_{\mathcal H_2}^2
			\le (2\sqrt3)^2\operatorname{tr}(r^\top r)=B_y^2 .
			\]
			Finally, the conditional decomposition yields $\mathbb E\|y_t\|_F^2=\mathbb E\|m_t\|_F^2+9\gamma_t^2$.
		\end{proof}
		\endgroup
		
		\subsection{Derivative of the mean projection at the origin}\label{ap:smooth}
		\begingroup
		\renewcommand{\proofname}{Proof of Lemma~\ref{lem:smooth}}
		\begin{proof}
			Identify each real $3\times3$ matrix with the vector of its nine entries in a fixed order. For $\gamma>0$, let $p_\gamma$ denote the density of $N(0,\gamma^2 I_9)$. By Lemma~\ref{lem:moment}, conditioning on $\mathscr A_t$ gives
			\[
			\mathbb E[P(y_t+L)\mid\mathscr A_t]
			=\int_{\mathbb R^{3\times3}}P(B)p_{\gamma_t}(B-m_t-L)\,dB .
			\]
			Fix $m_t$ and let $L$ range over a bounded set. Each derivative of the translated density is then bounded by a polynomial times a Gaussian, so we may differentiate under the integral sign. Since $p_\gamma(z)=\gamma^{-9}p_1(z/\gamma)$, the derivative of order $k$ has $L^1$ norm $\gamma^{-k}\|D^kp_1\|_{L^1}$. Together with $\|P(B)\|_F=\sqrt3$, this bounds the derivatives of the integral uniformly in $m_t,L$. Dominated convergence now allows us to differentiate through the outer expectation at every order, proving the bounds in \eqref{eq:6}.
			
			For any fixed $U,V\in O(3)$, the matrices $Uy_tV^\top$ and $y_t$ have the same law. Since $y_t+L$ is almost surely nonsingular, equivariance of the projection and differentiation at the origin give
			\[
			F_t(ULV^\top)=UF_t(L)V^\top,\qquad
			DF_t(0)[UDV^\top]=UDF_t(0)[D]V^\top .
			\]
			Taking $U=-I$, $V=I$ and $L=0$ gives $F_t(0)=0$. Independent sign changes in rows other than $i$ and columns other than $j$ preserve $E_{ij}$ and hence $DF_t(0)[E_{ij}]$, which must then be a multiple of $E_{ij}$. Row and column permutations make the multiplier $a_t$ independent of $i,j$.
			
			Differentiating the Gaussian integral at zero in direction $D$ and taking expectations yields
			\[
			DF_t(0)[D]=\gamma_t^{-1}\mathbb E\big[P(y_t)\langle g_t,D\rangle_F\big].
			\]
			Set $D=E_{ij}$, take the Frobenius inner product of both sides with $E_{ij}$, and sum over $i,j$. Substituting $P(y_t)=x_{t+1}$ gives the formula for $a_t$.
		\end{proof}
		\endgroup
		
		\subsection{Directional curvature of the nuclear norm}\label{ap:curve}
		\begingroup
		\renewcommand{\proofname}{Proof of Lemma~\ref{lem:curvature}}
		\begin{proof}
			Smoothness of the positive definite square root implies that $P(B)=B(B^\top B)^{-1/2}$ is smooth for nonsingular $B$. For any perturbation $E$, the variational formula gives
			\[
			\langle U,E\rangle_F\le\phi(B+E)-\phi(B)\le\langle P(B+E),E\rangle_F .
			\]
			By continuity of the projection, the two bounds differ by $o(\|E\|_F)$. Hence $\nabla\phi(B)=U$.
			Set $\Omega=\operatorname{skew}(U^\top D)$ and $r=\|B\|_F$. Since $\Omega$ is skew-symmetric, for every $s\in\mathbb R$ we have $U\exp(s\Omega/r)\in O(3)$. The variational formula then gives
			\[
			\phi(B+sD)\ge \langle U\exp(s\Omega/r), B+sD\rangle_F ,
			\]
			with equality at $s=0$, where the difference attains its minimum. Comparing second derivatives gives
			\[
			D^2\phi(B)[D,D]\ge
			\frac2r\langle\Omega,U^\top D\rangle_F+
			\frac1{r^2}\langle\Omega^2,U^\top B\rangle_F
			\ge\frac{\|\Omega\|_F^2}{r}.
			\]
			The last inequality follows from the orthogonality of symmetric and skew-symmetric matrices, Cauchy--Schwarz, and the bound $\|\Omega^2\|_F\le\|\Omega\|_F^2$.
		\end{proof}
		\endgroup
		
		\subsection{A lower bound on the first-order coefficient and existence of the reference process}\label{ap:gamma}
		\begingroup
		\renewcommand{\proofname}{Proof of Proposition~\ref{prop:gamma}}
		\begin{proof}
			We argue by induction, starting with $q_0=x_0$ and $\gamma_0=1$. Suppose that the reference process is defined through $q_t$.
			
			Fix $L\in\mathbb R^{3\times3}$, write $B=y_t+L$, and define
			\[
			\Psi_t(L)=\mathbb E\phi(y_t+L).
			\]
			The variational formula shows that $\phi$ is convex and $\sqrt3$-Lipschitz. By Lemma~\ref{lem:moment}, $B$ is almost surely nonsingular. In any direction $D$, the first difference quotient is bounded in absolute value by $\sqrt3\|D\|_F$. Dominated convergence and Lemma~\ref{lem:curvature} therefore give
			\[
			D\Psi_t(L)[D]=\mathbb E\langle P(B),D\rangle_F
			=\langle F_t(L),D\rangle_F .
			\]
			Thus $\nabla\Psi_t=F_t$, so Lemma~\ref{lem:smooth} implies that $\Psi_t$ is smooth. For $s\ne0$, convexity ensures that the symmetric second difference quotient
			\[
			\frac{\phi(B+sD)+\phi(B-sD)-2\phi(B)}{s^2}
			\]
			is nonnegative. As $s\to0$, it converges almost surely to $D^2\phi(B)[D,D]$. Fatou's lemma followed by \eqref{eq:7} yields
			\begin{equation}\label{eq:fatou}
				\begin{aligned}
					\langle D,DF_t(L)[D]\rangle_F
					&=D^2\Psi_t(L)[D,D]\ge\mathbb E D^2\phi(B)[D,D]\\
					&\ge\mathbb E\frac{\|\operatorname{skew}(P(B)^\top D)\|_F^2}{\|B\|_F}.
				\end{aligned}
			\end{equation}
			For $U\in O(3)$, the matrices $\{U^\top E_{ij}\}_{i,j}$ form an orthonormal basis. The orthogonal projection $\operatorname{skew}$ has rank three, so
			\[
			\sum_{i,j}\|\operatorname{skew}(U^\top E_{ij})\|_F^2=3 .
			\]
			Set $L=0$ in \eqref{eq:fatou}, so that $DF_t(0)[E_{ij}]=a_t E_{ij}$. Summing over the nine coordinate directions and applying Jensen's inequality, Cauchy--Schwarz, and Lemma~\ref{lem:moment}, we obtain
			\[
			9a_t\ge3\,\mathbb E\frac1{\|y_t\|_F}
			\ge \frac{3}{\mathbb E\|y_t\|_F}
			\ge\frac3{\sqrt{\mathbb E\|y_t\|_F^2}}\ge\frac3{B_y}.
			\]
			
			As in Lemma~\ref{lem:moment}, equivariance makes $r_{j,t+1}=\mathbb E(q_j^\top x_{t+1})$ a scalar multiple of $I$ for each $j\le t$. For some $\gamma_{t+1}\ge0$, the residual $v_{t+1}=x_{t+1}-\sum_{j\le t}q_jr_{j,t+1}$ in Definition~\ref{def:ref} satisfies, by orthogonality,
			\[
			\mathbb E(v_{t+1}^\top v_{t+1})=I-\sum_{j\le t}r_{j,t+1}^\top r_{j,t+1}
			=\gamma_{t+1}^2 I.
			\]
			This calculation requires no assumption on the invertibility of $r_{t+1,t+1}$. Each $q_j$ with $j\le t$ is $\mathscr A_t$-measurable, so independence and centering of the current Gaussian matrix give $\mathbb E\langle q_jr_{j,t+1},g_t\rangle_F=0$.
			It follows from \eqref{eq:6} and Cauchy--Schwarz that
			\[
			\begin{aligned}
				9\gamma_t a_t
				&=\mathbb E\langle x_{t+1},g_t\rangle_F
				=\mathbb E\langle v_{t+1},g_t\rangle_F\\
				&\le(\mathbb E\|v_{t+1}\|_F^2)^{1/2}(\mathbb E\|g_t\|_F^2)^{1/2}
				=3\sqrt3\,\gamma_{t+1}.
			\end{aligned}
			\]
			Consequently, $\gamma_{t+1}\ge\sqrt3\,a_t\gamma_t>0$, which proves that $r_{t+1,t+1}$ is invertible and completes the induction. Multiplying the inequalities over successive steps and using $\gamma_t\le1$ yields \eqref{eq:7a}.
		\end{proof}
		\endgroup
		
		\subsection{Smallest singular value of the mean projection}\label{ap:weak}
		\begingroup
		\renewcommand{\proofname}{Proof of Lemma~\ref{lem:weak}}
		\begin{proof}
			By orthogonal equivariance of $F_t$ and the singular value decomposition, we may take $L=\operatorname{diag}(\ell_1,\ell_2,\ell_3)$ with $\ell_i\ge0$. Every diagonal sign matrix $\Sigma$ satisfies $\Sigma L\Sigma=L$, so $\Sigma F_t(L)\Sigma=F_t(L)$ and $F_t(L)$ is diagonal. For $i\in\{1,2,3\}$, set
			\[
			L_i(s)=L+(s-\ell_i)E_{ii},\qquad
			f_i(s)=\big(F_t(L_i(s))\big)_{ii},\qquad s\in\mathbb R .
			\]
			The matrix $L_i(0)$ is unchanged by a sign change in row $i$, so equivariance gives $f_i(0)=0$.
			
			Fix $s\in[0,\ell_i]$ and set $B=y_t+L_i(s)$ and $U=P(B)$. Combining the identity
			$\|\operatorname{skew}(U^\top E_{ii})\|_F^2=(1-U_{ii}^2)/2$ with \eqref{eq:fatou} gives
			\[
			f_i'(s)=\langle E_{ii},DF_t(L_i(s))[E_{ii}]\rangle_F
			\ge\mathbb E\frac{1-U_{ii}^2}{2\|B\|_F}.
			\]
			Consider the difference between the squared norms of column $i$ and row $i$,
			\[
			J_i=\|Be_i\|^2-\|B^\top e_i\|^2=\sum_{k\ne i}(B_{ki}^2-B_{ik}^2).
			\]
			The polar decomposition $B=U(B^\top B)^{1/2}$ gives $\|Be_i\|=\|B^\top Ue_i\|$. Choose $v\in\{e_i,-e_i\}$ to minimize $\|Ue_i-v\|$. Then $\|Ue_i-v\|^2=2(1-|U_{ii}|)$, so
			\[
			\begin{aligned}
				|J_i|&=\big|\|B^\top Ue_i\|^2-\|B^\top v\|^2\big|\\
				&\le2\|B\|_F^2\|Ue_i-v\|
				\le 2\sqrt2\,\|B\|_F^2\sqrt{1-U_{ii}^2}.
			\end{aligned}
			\]
			Substituting this estimate into the derivative bound gives $f_i'(s)\ge\mathbb E[J_i^2/(16\|B\|_F^5)]$.
			
			Fix $k\ne i$. Given $\mathscr A_t$ and all other entries of $g_t$, the entry $G=(g_t)_{ki}$ remains standard normal by Lemma~\ref{lem:moment}. Set
			\[
			\beta=(m_t)_{ki},\qquad
			\zeta=\sum_{j\ne i,k}B_{ji}^2-\sum_{j\ne i}B_{ij}^2.
			\]
			The conditioning fixes $\beta$ and $\zeta$ since $m_t$ is $\mathscr A_t$-measurable and only $B_{ki}$ involves $G$. Thus $J_i=(\beta+\gamma_t G)^2+\zeta$. For $u_0>0$, the event $|J_i|\le u_0\gamma_t^2$ restricts $(G+\beta/\gamma_t)^2$ to an interval of length at most $2u_0$ in $[0,\infty)$. Its preimage under squaring has length at most $2\sqrt{2u_0}$. The bounded normal density gives a conditional probability at most $C\sqrt{u_0}$ uniformly in $\beta,\zeta$. Choosing $u_0$ sufficiently small and averaging yields
			\[
			\mathbb P(|J_i|\le u_0\gamma_t^2)\le1/4 .
			\]
			Since $\|L_i(s)\|_F\le L_*$, we also have $\mathbb E\|B\|_F^2\le2B_y^2+2L_*^2$. By Markov's inequality, there is an absolute constant $C'>0$ such that $\mathbb P(\|B\|_F>C'(1+L_*))\le1/4$. With probability at least $1/2$, neither exceptional event occurs. The contribution from this event alone gives
			\[
			f_i'(s)\ge
			\mathbb E\frac{J_i^2}{16\|B\|_F^5}
			\ge\frac{u_0^2\gamma_t^4}{32(C')^5(1+L_*)^5}.
			\]
			Set $c=u_0^2/[32(C')^5]$, where $u_0$ is absolute and $C'$ depends only on $B_y$. The bound on $f_i'(s)$ holds for each fixed $s\in[0,\ell_i]$ with the same constant. Since $f_i(0)=0$, integration gives $f_i(\ell_i)\ge c\gamma_t^4\ell_i/(1+L_*)^5$. Taking the minimum of the three nonnegative entries and using \eqref{eq:7a} yields \eqref{eq:9}.
		\end{proof}
		\endgroup
		
		\Needspace{14\baselineskip}
		\section{Projection perturbations and finite-sample errors}\label{ap:emp}
		
		\subsection{A weighted bound for jointly Gaussian perturbations}\label{ap:jump}
		\begingroup
		\renewcommand{\proofname}{Proof of Lemma~\ref{lem:jump}}
		\begin{proof}
			If $\delta\ge\gamma/2$, then $\|P(\cdot)\|=\sqrt3$ and $\mathbb E\|g\|\le3$ bound the left-hand side by $8\sqrt3$, which suffices. Assume henceforth that $\delta<\gamma/2$.
			
			For the Gaussian regression of $\Delta$ on $g$, set
			\[
			\mu_\Delta=\mathbb E\Delta,\qquad
			J_\Delta=\mathbb E[(\Delta-\mu_\Delta)g^\top],\qquad
			\varepsilon_\Delta=\Delta-\mu_\Delta-J_\Delta g .
			\]
			Since $\mathbb E(\varepsilon_\Delta g^\top)=0$, joint Gaussianity implies that $\varepsilon_\Delta$ and $g$ are independent. Set $D_\Delta=(\mathbb E\varepsilon_\Delta\varepsilon_\Delta^\top)^{1/2}$. Independently of $g$, draw $h\sim N(0,I_9)$. Without changing the joint law, we may write
			\[
			\Delta=\mu_\Delta+J_\Delta g+D_\Delta h,\qquad
			\delta^2=\|\mu_\Delta\|^2+\|J_\Delta\|_F^2+\|D_\Delta\|_F^2 .
			\]
			For $s\in[0,1]$, set
			\[
			T(s)=\gamma I_9+sJ_\Delta,\qquad
			B(s)=B+s\Delta=m+s\mu_\Delta+sD_\Delta h+T(s)g .
			\]
			Since $\|J_\Delta\|_{\rm op}\le\delta$, we have $s_{\min}(T(s))\ge\gamma-\delta>\gamma/2$. For each fixed $s$, conditional on $h$, the matrix $B(s)$ therefore has a density. The segment may still pass through singular matrices.
			
			To handle such crossings, we smooth the nuclear norm. For $\varepsilon>0$, choose a nonnegative smooth function $\varrho_\varepsilon$ of integral $1$ supported in the closed ball of radius $\varepsilon$ about the origin. Let $\phi_\varepsilon=\phi*\varrho_\varepsilon$, where $\phi$ is the nuclear norm. Convolution preserves convexity and the Lipschitz bound $\sqrt3$, so $\nabla^2\phi_\varepsilon$ is positive semidefinite and $\|\nabla\phi_\varepsilon\|\le\sqrt3$.
			For fixed $\varepsilon$, each second partial derivative of the kernel integrates to zero. Hence for $x\in\mathbb R^9$,
			\[
			\nabla^2\phi_\varepsilon(x)=\int_{\mathbb R^9}[\phi(x-z)-\phi(x)]\,\nabla^2\varrho_\varepsilon(z)\,dz .
			\]
			The absolute value of the bracketed difference is at most $\sqrt3\|z\|$. Thus the Hessian is bounded uniformly in $x$ for each fixed $\varepsilon$.
			
			Set $\omega=1+\|g\|^2+\|h\|^2$. The regression formula and Cauchy--Schwarz give $\|\Delta\|\le\delta\sqrt\omega$. Integrating along $B(s)$ and bounding the operator norm of the positive semidefinite Hessian by its trace, we obtain
			\begin{align*}
				&(1+\|g\|)\|\nabla\phi_\varepsilon(B+\Delta)-\nabla\phi_\varepsilon(B)\|\\
				&\quad\le (1+\|g\|)\int_0^1\|\nabla^2\phi_\varepsilon(B(s))\Delta\|\,ds
				\le C\delta\int_0^1 \omega\operatorname{tr}\nabla^2\phi_\varepsilon(B(s))\,ds .
			\end{align*}
			
			For fixed $h,s$, set $v(g)=T(s)^{-1}\nabla\phi_\varepsilon(B(s))$. By the chain rule and cyclicity of the trace,
			\[
			\operatorname{div}_g v
			=\operatorname{tr}(T(s)^{-1}\nabla^2\phi_\varepsilon(B(s))T(s))
			=\operatorname{tr}\nabla^2\phi_\varepsilon(B(s)).
			\]
			For fixed $\varepsilon$, the gradient and Hessian are bounded, so all terms below are integrable. Gaussian decay eliminates the boundary terms. We apply Gaussian integration by parts~\cite{Stein81} to each component of $\omega v$ in the corresponding coordinate of $g$, then average over $h$. Since $\nabla_g\omega=2g$ and $\|T(s)^{-1}\|_{\rm op}\le 2/\gamma$, we obtain
			\begin{align*}
				\mathbb E[\omega\operatorname{tr}\nabla^2\phi_\varepsilon(B(s))]
				&=\mathbb E[(\omega g-\nabla_g\omega)^\top T(s)^{-1}\nabla\phi_\varepsilon(B(s))]\\
				&\le (2\sqrt3/\gamma)\,\mathbb E[(\omega+2)\|g\|]\le C/\gamma .
			\end{align*}
			
			The weighted trace is nonnegative, so Tonelli's theorem allows us to interchange expectation and integration along the segment. The expected weighted norm of the gradient difference is therefore at most $C\delta/\gamma$, uniformly in $\varepsilon$. Both endpoints are almost surely nonsingular. As $\varepsilon\downarrow0$, the smoothed gradients there converge to the unique polar factors. The integrable majorant $2\sqrt3(1+\|g\|)$ now gives \eqref{eq:10} by dominated convergence. The same proof applies under any conditional law satisfying the hypotheses.
		\end{proof}
		\endgroup
		
		\subsection{Weights, empirical cross-moments, and random shifts}\label{ap:moments}
		We work in the transformed coordinates and use the conditional Gaussian construction with history $\mathscr I_t$ and weights as in Section~\ref{sec:emp}. The parameters are as in~\eqref{eq:scales} and~\eqref{eq:unified-J}.
		The weight $w^-_{t,i}$ is $\mathscr I_t$-measurable. The reference orthogonalization formula and $\|r_{jt}\|_{\rm op}\le1$ give
		\[
		\|\bar Q_{t,i}\|
		\le \gamma_t^{-1}\Big(\sqrt3+\sum_{j<t}\|\bar Q_{j,i}\|\Big)
		\le \sqrt3\,\alpha^t w_{t-1,i}.
		\]
		It follows that
		\begin{equation}\label{eq:11}
			w^-_{t,i}\le 3\Gamma w_{t-1,i},\qquad
			w_{t,i}=w^-_{t,i}+\|G_{t,i}\|.
		\end{equation}
		The second-moment identities $\mathbb E\|q_j\|^2=3$ and $\mathbb E\|g_j\|^2=9$ give, by Cauchy--Schwarz,
		$\mathbb E\mathbb E_n w_{t,i}^2\le C N^2$. Since $w^-_{t,i}\le w_{t,i}$, Markov's inequality yields
		\begin{equation}\label{eq:emp-weight}
			\mathbb P\{\mathbb E_n(w^-_{t,i})^2>R\}\le C N^2/R .
		\end{equation}
		This event is $\mathscr I_t$-measurable.
		
		\begin{lemma}[Empirical cross-moments and Gaussian terms]\label{lem:emp-moment}
			Fix $0\le t\le T$ and consider the inequalities
			\begin{equation}\label{eq:12}
				\begin{aligned}
					\|\langle\bar Q_j,\bar X^t\rangle_n-r_{jt}\|&\le Rb
					&&(0\le j<t),\\
					\|\langle G_j,\bar Q_t\rangle_n-d_{jt}\|&\le Rb
					&&(0\le j<t),\\
					\|\langle Q_j,G_t\rangle_n\|&\le Rb
					&&(0\le j\le t),\\
					\|S_t\|/\sqrt n&\le Rb .
				\end{aligned}
			\end{equation}
			For each fixed index in the first two rows, the corresponding inequality fails with probability at most $CN^2/R^2$.
			The last two rows are needed only when orthogonalization succeeds through the current step. On that event, the conditional probability of failure given $\mathscr I_t$ is at most $12/R^2$ for each fixed index in either row.
		\end{lemma}
		\begin{proof}
			For independent, identically distributed random matrices $V_1,\ldots,V_n$ with finite second moments, we have
			\[
			\mathbb E\|\mathbb E_n V_i-\mathbb E V_1\|^2\le b^2\mathbb E\|V_1\|^2 .
			\]
			For each fixed index, the first two rows average $q_j^\top x_t$ and $g_j^\top q_t$, respectively, over independent reference copies at the nodes.
			Since $x_t\in O(3)$ and $\mathbb E(q_j^\top q_j)=I$, we have $\mathbb E\|q_j^\top x_t\|^2=\mathbb E\|q_j\|^2=3$. In the second row, $q_t$ and $g_j$ may be dependent, so we split the expectation according to the size of $\|g_j\|$.
			Iterating the reference orthogonalization bound with $\gamma_k^{-1}\le\alpha^k$ gives, for a constant $C_{\rm tr}>0$ depending only on $\alpha$,
			\[
			\begin{aligned}
				\|q_k\|&\le \gamma_k^{-1}\Big(\sqrt3+\sum_{\ell<k}\|q_\ell\|\Big),\\
				\sqrt3+\sum_{k=0}^t\|q_k\|
				&\le\sqrt3\prod_{k=0}^t(1+\gamma_k^{-1})\le e^{C_{\rm tr}N^2}.
			\end{aligned}
			\]
			Set $z=\kappa N$ for a fixed $\kappa>0$ with $\kappa^2>8C_{\rm tr}$. Since
			$\mathbb E[\|g_j\|^2e^{\|g_j\|^2/4}]<\infty$, we have
			\[
			\begin{aligned}
				\mathbb E\|g_j^\top q_t\|^2
				&\le z^2\mathbb E\|q_t\|^2+
				e^{2C_{\rm tr}N^2}\mathbb E\big[\|g_j\|^2\mathbf1_{\{\|g_j\|>z\}}\big]\\
				&\le 3z^2+C e^{2C_{\rm tr}N^2-z^2/4}\le C N^2 .
			\end{aligned}
			\]
			Since $\mathbb E(q_j^\top x_t)=r_{jt}$ and $\mathbb E(g_j^\top q_t)=d_{jt}$, Markov's inequality applied to the squared deviations of the empirical averages gives the first two probability bounds.
			For the last two rows, condition on $\mathscr I_t$. When orthogonalization succeeds, $Q_j^\top Q_j=nI$, so each of the three columns of $Q_j^\top G_t/n$ is centered Gaussian with conditional covariance $I/n$.
			Using also the GOE law of $S_t$, we obtain
			\[
			\mathbb E_t\|\langle Q_j,G_t\rangle_n\|^2=9/n,\qquad
			\mathbb E_t\|S_t/\sqrt n\|^2=12/n .
			\]
			Applying Markov's inequality conditionally gives the remaining bounds.
		\end{proof}
		
		\begin{lemma}[Reference average under an $\mathscr I_t$-measurable shift]\label{lem:emp-shift}
			Fix $0\le t\le T$. For any given $\mathscr I_t$-measurable matrix $L^\circ\in\mathbb R^{3\times3}$, there is an exceptional event of probability at most $C/R^2+e^{-R}$ outside of which $\|L^\circ\|\le L_*$ implies
			\begin{equation}\label{eq:13}
				\left\|\mathbb E_n P(\bar Y_{t,i}+L^\circ)-F_t(L^\circ)\right\|\le 2Rb .
			\end{equation}
		\end{lemma}
		\begin{proof}
			Let $g$ be a standard $3\times3$ Gaussian matrix independent of $\mathscr I_t$ and $\mathbb E_g$ the expectation over $g$ alone. For deterministic $L$, set
			\[
			f_i(L)=\mathbb E_g P(\bar m_{t,i}+\gamma_tg+L),\qquad
			h(L)=\mathbb E_n f_i(L)-F_t(L).
			\]
			Conditioning on $\mathscr I_t$ fixes $L^\circ$, so $\mathbb E_t\widehat X_i^{t+1}(L^\circ)=f_i(L^\circ)$. We can therefore decompose the difference in~\eqref{eq:13} as
			\[
			\mathbb E_n\big[\widehat X_i^{t+1}(L^\circ)-f_i(L^\circ)\big]+h(L^\circ).
			\]
			Conditional on $\mathscr I_t$, the bracketed terms are independent and centered, with second moments at most $3$.
			Their average has conditional second moment at most $3/n$, so its norm exceeds $Rb$ with conditional probability at most $3/R^2$.
			
			To control the second term, first fix a deterministic $L$. Under the unconditional law, the matrices $f_i(L)$ are independent and identically distributed with mean $F_t(L)$ and entries in $[-1,1]$.
			If $\|h(L)\|>Rb/2$, at least one entry exceeds $Rb/6$ in absolute value. Applying Hoeffding's inequality~\cite[Theorem~2, Eq.~(2.6)]{Hoeffding63} across nodes and taking a union bound over the nine entries gives
			\[
			\mathbb P\{\|h(L)\|>Rb/2\}\le18\exp\{-n(Rb/6)^2/2\}=18e^{-R^2/72}.
			\]
			By~\eqref{eq:6} and the Gaussian convolution estimate in its proof, the Lipschitz constants of $f_i$ and $F_t$ are $O(\Gamma)$ uniformly in $\bar m_{t,i}$.
			Thus for some absolute constant $C_{\rm Lip}>0$,
			\[
			\|h(L)-h(L')\|\le C_{\rm Lip}\Gamma\|L-L'\|.
			\]
			Set $\varepsilon_{\rm net}=b/(2C_{\rm Lip}\Gamma)$. By the standard volume bound, the nine-dimensional ball $\{\|L\|\le L_*\}$ admits a deterministic $\varepsilon_{\rm net}$-net $\mathcal N$ satisfying
			\[
			|\mathcal N|\le (1+2L_*/\varepsilon_{\rm net})^9,\qquad
			\log|\mathcal N|\le C(1+\ell_n+T^2).
			\]
			Since $R=e^{2\ell_n}$, for all sufficiently large $n$ the union bound over the net gives a failure probability of at most $18|\mathcal N|e^{-R^2/72}\le e^{-R}$.
			If every net point has deviation at most $Rb/2$, the Lipschitz bound yields $\sup_{\|L\|\le L_*}\|h(L)\|\le Rb/2+b/2\le Rb$.
			Evaluating at $L^\circ$ and applying the conditional bound for the first term proves the lemma.
		\end{proof}
		
		For the $\mathscr I_t$-measurable shift $L^\circ=L_t$ (extended by zero where undefined), Lemma~\ref{lem:emp-shift} controls the second term in~\eqref{eq:emp-split}.
		
		\subsection{One-step prediction and the recursion for the trajectory error}\label{ap:step}
		\begingroup
		\renewcommand{\proofname}{Proof of Proposition~\ref{prop:step}}
		\begin{proof}
			For $0\le t\le T$, define the event
			\[
			\begin{aligned}
				\mathcal C_t={}&\{\text{orthogonalization succeeds at steps }0,\ldots,t-1\}\\
				&{}\cap\{\xi_t\le J^{-1},\ \|L_t\|\le L_*,\ \mathbb E_n(w^-_{t,i})^2\le R\}\\
				&{}\cap\{\text{the first two rows of \eqref{eq:12} hold for all }0\le j<t\}.
			\end{aligned}
			\]
			We have $\mathcal C_t\in\mathscr I_t$, and conditioning on $\mathscr I_t$ leaves the joint law of $(G_t,S_t)$ unchanged by independence. We work on $\mathcal C_t$ throughout Steps~1--4.
			
			\par\smallskip\noindent\textbf{Step 1. Orthogonalization and coefficient bounds.}
			For $j<t$, write
			\[
			\begin{aligned}
				R_{jt}-r_{jt}
				={}&\langle Q_j-\bar Q_j,X^t\rangle_n
				+\langle\bar Q_j,X^t-\bar X^t\rangle_n\\
				&+\langle\bar Q_j,\bar X^t\rangle_n-r_{jt}.
			\end{aligned}
			\]
			Right multiplication by $X_i^t$ preserves the Frobenius norm, and the weights satisfy $w_{t-1,i}\ge\|\bar Q_{j,i}\|$.
			Hence the norms of the first two terms sum to at most $E_t$. The first row of~\eqref{eq:12} then gives
			$\|R_{jt}-r_{jt}\|\le E_t+Rb\le R\xi_t$.
			Orthogonality of the $Q_j$ and orthogonality of the $q_j$ in expectation give $\|R_{jt}\|_{\rm op},\|r_{jt}\|_{\rm op}\le1$. Comparing the two residual Gram matrices, we obtain
			\[
			\begin{aligned}
				\|R_{tt}^2-\gamma_t^2I\|
				&\le\sum_{j<t}\|R_{jt}^\top R_{jt}-r_{jt}^\top r_{jt}\|\\
				&\le 2NR\xi_t\le 2NR/J <1/(2\Gamma^2)\le \gamma_t^2/2 .
			\end{aligned}
			\]
			The strict inequality uses $N\Gamma^2R=o(J)$ from~\eqref{eq:J-check}.
			Thus every eigenvalue $\zeta$ of $R_{tt}$ satisfies $\zeta^2\ge\gamma_t^2/2$, so orthogonalization succeeds at this step.
			Squaring and summing $|\zeta-\gamma_t|\le|\zeta^2-\gamma_t^2|/\gamma_t$ over the eigenvalues and using their lower bound yields
			\begin{equation}\label{eq:emp-diag}
				\|R_{tt}-\gamma_t I\|\le 2N\Gamma R\xi_t,\qquad
				\|R_{tt}^{-1}\|_{\rm op}\le 2/\gamma_t\le 2\Gamma .
			\end{equation}
			To compare $Q_t$ and $\bar Q_t$, subtract the stacked reference recursion from~\eqref{eq:2} and rearrange to obtain
			\[
			\begin{aligned}
				(Q_t-\bar Q_t)R_{tt}
				={}&X^t-\bar X^t-\sum_{j<t}(Q_j-\bar Q_j)R_{jt}\\
				&-\sum_{j\le t}\bar Q_j(R_{jt}-r_{jt}).
			\end{aligned}
			\]
			For $j\le t$, the pointwise bound $w_{t-1,i}\|\bar Q_{j,i}\|\le(w^-_{t,i})^2$ gives $|\bar Q_j|_{w_{t-1}}\le R$.
			Using $\|R_{jt}-r_{jt}\|\le2N\Gamma R\xi_t$ for all $j\le t$ and the inverse bound in~\eqref{eq:emp-diag}, we obtain
			\[
			|Q_t-\bar Q_t|_{w_{t-1}}
			\le 2\Gamma\big(E_t+2N^2\Gamma R^2\xi_t\big)
			\le 6N^2\Gamma^2R^2\xi_t .
			\]
			Define the $\mathscr I_t$-measurable cross-moments
			\[
			v_{jt}=\langle G_j,Q_t\rangle_n\qquad(0\le j<t).
			\]
			Since the weights include past Gaussian blocks, the second row of~\eqref{eq:12} gives
			\begin{equation}\label{eq:emp-v}
				\|v_{jt}-d_{jt}\|\le |Q_t-\bar Q_t|_{w_{t-1}}+Rb
				\le 7N^2\Gamma^2R^2\xi_t .
			\end{equation}
			\par\smallskip\noindent\textbf{Step 2. Conditional means of the GPM and reference noise terms.}
			For the GPM noise term $Y_t$, recall that $m_t^{\mathrm{act}}=\mathbb E_tY_t$. By~\eqref{eq:3}, \eqref{eq:4}, and~\eqref{eq:5}, using $\langle B_j,Q_t\rangle_n=v_{jt}$ for $j<t$, we have
			\[
			\begin{aligned}
				m_t^{\mathrm{act}}&=\sum_{j<t} B_jR_{jt}+\sum_{j<t}Q_jv_{jt}R_{tt},\\
				\bar m_t&=\sum_{j<t}\bar B_jr_{jt}+\sum_{j<t}\bar Q_jd_{jt}r_{tt},\\
				Y_t&=m_t^{\mathrm{act}}+\big[(I-\Pi_t)G_t+bQ_tS_t\big]R_{tt}.
			\end{aligned}
			\]
			We first bound the coefficients in these sums. For any unit vectors $p_1,p_2\in\mathbb R^3$, we have $\mathbb E\|g_kp_1\|^2=3$ and $\mathbb E\|q_jp_2\|^2=1$.
			Cauchy--Schwarz therefore gives $\|d_{kj}\|_{\rm op}\le\sqrt3$ for $k\le j$.
			For $k\le j<t$, the accumulated coefficient error gives $\|D_{kj}\|_{\rm op}\le\sqrt3+E_t\le3$.
			Moreover, \eqref{eq:J-check} and~\eqref{eq:emp-v} give $7N^2\Gamma^2R^2\xi_t<1$, so $\|v_{jt}\|_{\rm op}\le3$.
			For $j<t$, the common Gaussian term $G_j$ cancels in $B_j-\bar B_j$, giving
			\[
			B_j-\bar B_j=\sum_{k\le j}
			\big[(Q_k-\bar Q_k)D_{kj}+\bar Q_k(D_{kj}-d_{kj})\big].
			\]
			Using the bounds $|G_j|_{w_{t-1}}\le\mathbb E_n(w^-_{t,i})^2\le R$ and $|\bar Q_k|_{w_{t-1}}\le R$, we obtain
			\[
			\begin{aligned}
				|B_j-\bar B_j|_{w_{t-1}}&\le (3+R)E_t\le 4R\xi_t,\\
				|\bar B_j|_{w_{t-1}}&\le R+\sqrt3\,jR\le 3NR .
			\end{aligned}
			\]
			These estimates and Step~1 show that the difference between the first sums in $m_t^{\mathrm{act}}$ and $\bar m_t$ has weighted norm at most $N(4R+3NR^2)\xi_t$.
			For the second sums, separate the errors in the three factors by writing
			\[
			\begin{aligned}
				Q_jv_{jt}R_{tt}-\bar Q_jd_{jt}r_{tt}
				={}&(Q_j-\bar Q_j)v_{jt}R_{tt}
				+\bar Q_j(v_{jt}-d_{jt})R_{tt}\\
				&+\bar Q_jd_{jt}(R_{tt}-r_{tt}).
			\end{aligned}
			\]
			Summed over $j<t$, the first term contributes at most $3E_t$ in weighted norm. By
			\eqref{eq:emp-v} and~\eqref{eq:emp-diag}, the last two terms together contribute at most
			$NR(7N^2\Gamma^2R^2+4N\Gamma R)\xi_t$. Combining the bounds for both sums gives
			\begin{equation}\label{eq:emp-mean}
				|m_t^{\mathrm{act}}-\bar m_t|_{w_{t-1}}
				\le C N^3\Gamma^2 R^3 \xi_t .
			\end{equation}
			\par\smallskip\noindent\textbf{Step 3. Conditional second moment of the input error.}
			At node $i$, write the input error and its conditional root mean square as
			\[
			\Delta_i=Y_{t,i}-\bar Y_{t,i},\qquad
			\delta_i=(\mathbb E_t\|\Delta_i\|^2)^{1/2}.
			\]
			The decomposition in Step~2 and the identity $\bar Y_{t,i}=\bar m_{t,i}+\gamma_tG_{t,i}$ give
			\[
			\Delta_i=(m_t^{\mathrm{act}}-\bar m_t)_i+G_{t,i}(R_{tt}-\gamma_tI)
			-(\Pi_tG_t)_iR_{tt}+bQ_{t,i}S_tR_{tt}.
			\]
			Given $\mathscr I_t$, the right-hand side is affine in $(G_t,S_t)$. Thus $(G_{t,i},\Delta_i)$ is conditionally jointly Gaussian, as required in Step~4.
			Since $\Pi_t$ is an orthogonal projection, each column of $\Pi_tG_t$ has conditional covariance $\Pi_t$.
			Write $(\Pi_t)_{ii}$ for the $i$th diagonal block of size $3\times3$. Using also $\mathbb E_t[S_tS_t^\top]=4I$, we obtain
			\[
			\begin{aligned}
				\mathbb E_t\|(\Pi_tG_t)_i\|^2
				&=3\operatorname{tr}((\Pi_t)_{ii})
				=3b^2\sum_{j\le t}\|Q_{j,i}\|^2,\\
				\mathbb E_t\|bQ_{t,i}S_t\|^2&=4b^2\|Q_{t,i}\|^2 .
			\end{aligned}
			\]
			We also have $\mathbb E_t\|G_{t,i}(R_{tt}-\gamma_tI)\|^2=3\|R_{tt}-\gamma_tI\|^2$
			and $\|R_{tt}\|_{\rm op}\le1$. The triangle inequality in conditional $L^2$ now gives
			\[
			\delta_i\le\|(m_t^{\mathrm{act}}-\bar m_t)_i\|
			+\sqrt3\|R_{tt}-\gamma_tI\|+Cb\sum_{j\le t}\|Q_{j,i}\|.
			\]
			By Cauchy--Schwarz, $\mathbb E_n\|Q_{j,i}\|^2=3$ and $\mathbb E_n w_{t-1,i}^2\le R$ imply
			$\mathbb E_n w_{t-1,i}\|Q_{j,i}\|\le\sqrt{3R}$. Averaging the bound on $\delta_i$ with weights $w_{t-1,i}$ and using~\eqref{eq:emp-mean} and~\eqref{eq:emp-diag}, we obtain
			\begin{equation}\label{eq:emp-rms}
				\begin{aligned}
					\mathbb E_n w_{t-1,i}\delta_i
					&\le C N^3\Gamma^2R^3\xi_t+2\sqrt{3R}\,N\Gamma R\xi_t+CN\sqrt R\,b\\
					&\le C N^3\Gamma^2R^3\xi_t .
				\end{aligned}
			\end{equation}
			\par\smallskip\noindent\textbf{Step 4. Projection errors and weight updates.}
			With the updated weights, set
			\[
			\begin{aligned}
				A_t^{(1)}&=|X^{t+1}-\widehat X^{t+1}(L_t)|_{w_t},&
				A_t^{(2)}&=|X^{t+1}-\bar X^{t+1}|_{w_t},\\
				A_t^{(3)}&=\sum_{j\le t}|Q_j-\bar Q_j|_{w_t}.
			\end{aligned}
			\]
			Conditionally on $\mathscr I_t$, apply Lemma~\ref{lem:jump} at node $i$ with $\gamma=\gamma_t$, $g=G_{t,i}$ and
			\[
			\begin{aligned}
				A_t^{(1)}&:\quad m=\bar m_{t,i}+L_t,\qquad &&\Delta=\Delta_i,\\
				A_t^{(2)}&:\quad m=\bar m_{t,i}, &&\Delta=\Delta_i+L_t.
			\end{aligned}
			\]
			In both cases, $m$ is $\mathscr I_t$-measurable. By Step~3, $(g,\Delta)$ is conditionally jointly Gaussian in the first case, and adding the $\mathscr I_t$-measurable shift $L_t$ preserves this property in the second. The conditional root mean squares are at most $\delta_i$ and $\delta_i+\|L_t\|$, respectively.
			By~\eqref{eq:11}, $w_{t,i}\le3\Gamma w_{t-1,i}(1+\|G_{t,i}\|)$. We take the $\mathscr I_t$-measurable factor $3\Gamma w_{t-1,i}$ outside the conditional expectation and apply~\eqref{eq:10} to the remaining weighted error. Averaging over nodes requires no conditional independence. By~\eqref{eq:emp-rms},
			\[
			\begin{aligned}
				\mathbb E_t A_t^{(1)}
				&\le C\Gamma\gamma_t^{-1}\mathbb E_n w_{t-1,i}\delta_i
				\le C N^3\Gamma^4R^3\xi_t,\\
				\mathbb E_t A_t^{(2)}
				&\le C\Gamma\gamma_t^{-1}\mathbb E_n w_{t-1,i}(\delta_i+\|L_t\|)\\
				&\le C\Gamma^2(N^3\Gamma^2R^3\xi_t+\sqrt R\,\|L_t\|)
				\le C N^3\Gamma^4R^3(\xi_t+\|L_t\|).
			\end{aligned}
			\]
			For $j\le t$, the difference $Q_j-\bar Q_j$ is $\mathscr I_t$-measurable, so only the weight needs to be averaged. Since
			$\mathbb E_t w_{t,i}\le3\Gamma w_{t-1,i}+3\le6\Gamma w_{t-1,i}$, Step~1 gives
			\[
			\mathbb E_t A_t^{(3)}
			\le 6\Gamma\big(E_t+6N^2\Gamma^2R^2\xi_t\big)
			\le C N^2\Gamma^3R^2\xi_t.
			\]
			Choose a sufficiently large absolute constant $C_{\rm M}$ and define $u_1,u_2,u_3$ by
			\[
			u_1=u_3=C_{\rm M} N^3\Gamma^4 R^3\xi_t,\qquad
			u_2=C_{\rm M} N^3\Gamma^4 R^3(\xi_t+\|L_t\|).
			\]
			For each $k=1,2,3$, on $\mathcal C_t$ the bound $u_k$ is strictly positive and $\mathscr I_t$-measurable, with $\mathbb E_t A_t^{(k)}\le u_k$.
			On $\mathcal C_t^c$, extend $A_t^{(k)},u_k$ by $0,1$, respectively.
			Applying Markov's inequality conditionally gives, for $k=1,2,3$,
			\[
			\mathbb P\big(\mathcal C_t\cap\{A_t^{(k)}>Ru_k\}\big)
			=\mathbb E\!\left[\mathbf1_{\mathcal C_t}
			\mathbb P\{A_t^{(k)}>Ru_k\mid\mathscr I_t\}\right]\le R^{-1}.
			\]
			\par\smallskip\noindent\textbf{Step 5. Combined error and probability bounds.}
			Suppose $\mathcal C_t$ occurs and the last two rows of~\eqref{eq:12}, the bound~\eqref{eq:13} for $L^\circ=L_t$, and the inequalities $A_t^{(k)}\le Ru_k$ for $1\le k\le3$ all hold.
			For $j<t$, the identity $D_{jt}=v_{jt}-\langle Q_j,G_t\rangle_n$ gives
			$\|D_{jt}-d_{jt}\|\le7N^2\Gamma^2 R^2\xi_t+Rb$.
			On the diagonal, $D_{tt}=-\langle Q_t,G_t\rangle_n+bS_t$ and $d_{tt}=0$, so $\|D_{tt}-d_{tt}\|\le2Rb$.
			Thus for every $j\le t$ we have $\|D_{jt}-d_{jt}\|\le8N^2\Gamma^2R^2\xi_t$.
			
			Since $w_{t,i}\ge1$, the weighted projection error with the common shift $L_t$ bounds the norm of the first term in~\eqref{eq:emp-split}. The bound on the reference average and~\eqref{eq:J-check} then give
			\[
			\begin{aligned}
				\|M_{t+1}-F_t(L_t)\|
				&\le A_t^{(1)}+
				\|\mathbb E_n P(\bar Y_{t,i}+L_t)-F_t(L_t)\|\\
				&\le Ru_1+2Rb\le C N^3\Gamma^4R^4\xi_t\le J\xi_t .
			\end{aligned}
			\]
			In~\eqref{eq:emp-error}, the earlier coefficient errors sum to at most $E_t$. Applying the preceding estimates to the $t+1$ new pairs of coefficients gives
			\[
			\begin{aligned}
				E_{t+1}
				&\le A_t^{(2)}+A_t^{(3)}+E_t
				+\sum_{j\le t}\big(\|R_{jt}-r_{jt}\|+\|D_{jt}-d_{jt}\|\big)\\
				&\le R(u_2+u_3)+E_t+N(2N\Gamma R+8N^2\Gamma^2R^2)\xi_t\\
				&\le C N^3\Gamma^4R^4(\xi_t+\|L_t\|)\le J(\xi_t+\|L_t\|).
			\end{aligned}
			\]
			This proves~\eqref{eq:14}.
			
			Finally, take a union bound over $0\le t\le T$. The weight estimate~\eqref{eq:emp-weight} accounts for at most $N$ exceptional events,
			and the four rows of~\eqref{eq:12} account for at most $CN^2$. For the last two rows, we integrate the conditional failure probabilities over the $\mathscr I_t$-measurable event that orthogonalization succeeds through step $t$, retaining the same upper bounds.
			Lemma~\ref{lem:emp-shift} contributes at most $N(C/R^2+e^{-R})$ for the extended shifts $L_t$.
			The three conditional Markov bounds in Step~4 contribute at most $3N/R$ in total. Summing all contributions bounds the failure probability by
			\[
			C\left(\frac{N^3}{R}+\frac{N^4}{R^2}+N e^{-R}\right)
			\le C/\scaleD.
			\]
			The last inequality uses $N\le \ell_n+1$ and $R=e^{2\ell_n}$. Outside the union of these exceptional events, whenever the hypotheses hold at step $t$, the event $\mathcal C_t$ occurs and all estimates in Step~5 apply. This proves the simultaneous bounds.
		\end{proof}
		\endgroup
		
		\section{Small-ball probabilities for the normalized initial overlap}\label{ap:init}
		\begingroup
		\renewcommand{\proofname}{Proof of Lemma~\ref{lem:init}}
		\begin{proof}
			In the original coordinates, let $U_i=Z_i^\top X_i^0$. By Haar invariance and independence of the initial blocks, the $U_i$ are independent and centered, with $\|U_i\|_F^2=3$. Thus the squared Frobenius norm of $H=n^{-1/2}\sum_i U_i$ has expectation $3$.
			Partition the node indices into sets $\mathcal I_1,\mathcal I_2$ whose sizes differ by at most one, and write
			\[
			H_j=n^{-1/2}\sum_{i\in\mathcal I_j} U_i \quad(j=1,2),\qquad H=H_1+H_2 .
			\]
			Expand the fourth power of any entry of $H_j$. Every term in which an index appears exactly once has mean zero. At most $Cn^2$ terms remain, each bounded in absolute value by $1$ before normalization. Hence $\mathbb E\|H_j\|_F^4\le C$.
			
			Fix $j\in\{1,2\}$ and let $m=|\mathcal I_j|\ge4$. For any fixed unit vector $v\in\mathbb R^3$, $U_iv$ is uniform on the unit sphere, so its projection onto any unit vector is uniform on $[-1,1]$ by the spherical zone area formula.
			Let $\sinc r=\sin(r)/r$ for $r\ne0$ and $\sinc 0=1$. For $\xi\in\mathbb R^3$, independence gives the characteristic function of $H_jv$~\cite[Section~2]{BSV16}
			\[
			\varphi_j(\xi)=\sinc(\|\xi\|/\sqrt n)^m .
			\]
			The Taylor expansion at zero, compactness on bounded intervals away from zero, and decay at infinity yield constants $c>0$ and $0<\theta<1$ such that
			$|\sinc r|\le e^{-cr^2}$ for $0\le r\le1$ and $|\sinc r|\le\min(\theta,1/r)$ for $r\ge1$.
			Integrating in spherical coordinates with $\|\xi\|=\sqrt n\,r$ gives
			\[
			\int_{\mathbb R^3}|\varphi_j(\xi)|\,d\xi
			\le 4\pi n^{3/2}\left(\int_0^1r^2e^{-cmr^2}\,dr+
			\theta^{m-4}\int_1^\infty r^{-2}\,dr\right)\le C .
			\]
			Indeed, the first integral is $O(m^{-3/2})$, and since $m\ge(n-1)/2$ and $\theta<1$, both $n^{3/2}m^{-3/2}$ and $n^{3/2}\theta^{m-4}$ are uniformly bounded.
			For any $a\in\mathbb R^3$ and $x>0$, a Gaussian majorant, Fourier inversion and Fubini's theorem give
			\[
			\mathbb P\{\|H_jv-a\|\le x\}
			\le e^{1/2}\mathbb E e^{-\|H_jv-a\|^2/(2x^2)}
			\le Cx^3\int_{\mathbb R^3} e^{-x^2\|\xi\|^2/2}|\varphi_j(\xi)|\,d\xi
			\le Cx^3 .
			\]
			This estimate is uniform in the center $a$, and the sum over the other index set is independent of $H_j$. Conditioning on $H_j$, we apply the estimate to that sum with center $-H_jv$ and twice the radius to obtain
			$\mathbb P\{\|Hv\|\le 2x\mid H_j\}\le Cx^3$.
			If $\|H\|_F>r$, then $\|H_j\|_F>r/2$ for at least one of the two sums. Combining the conditional estimate with the fourth-moment bound therefore gives, for $r\ge1$,
			\begin{equation}\label{eq:joint-small}
				\mathbb P\{\|Hv\|\le2x,\ \|H\|_F>r\}
				\le Cx^3\sum_{j=1}^2\mathbb P\{\|H_j\|_F>r/2\}
				\le Cx^3r^{-4}.
			\end{equation}
			
			For $0<x\le1$ and $r\ge1$, consider the shell $r<\|H\|_F\le2r$. Set $\delta=x/(2r)$ and choose a deterministic $\delta$-net of the unit sphere.
			For the net, take a maximal $\delta$-separated subset. The spherical caps of chordal radius $\delta/2$ centered at the net points have disjoint interiors and area $\pi(\delta/2)^2$ each. Thus the net has at most $C(r/x)^2$ points.
			If $s_{\min}(H)\le x$, some net point $v$ lies within distance $\delta$ of a unit right singular vector for the smallest singular value. On this shell, we then have
			$\|Hv\|\le x+2r\delta=2x$.
			By \eqref{eq:joint-small} and a union bound over the net, this shell contributes at most $Cxr^{-2}$ to the small-ball probability.
			Summing over $r=1,2,4,\ldots$ gives a total of at most $Cx$. On the event $\|H\|_F\le1$, an $x$-net and the unconditional small-ball estimate in each fixed direction give the bound $Cx^{-2}x^3=Cx$.
			For $x>1$, the trivial bound of $1$ suffices. Letting $x\downarrow0$ proves almost sure invertibility. Finally, Markov's inequality and \eqref{eq:hsmall} yield
			$\mathbb P(\mathcal H^c)\le 3/\scaleD^2+C/\scaleD$.
		\end{proof}
		\endgroup
		
		\Needspace{14\baselineskip}
		\section{The auxiliary GPM and leave-one-out sequences}\label{ap:local}
		We use the original coordinates, the notation of Section~\ref{sec:local}, and the assumptions of Section~\ref{sub:aux} on $n$ and $\sigma$.
		\subsection{Projection bounds and optimal alignment}\label{ap:align}
		\begingroup
		\renewcommand{\proofname}{Proof of Lemma~\ref{lem:loc-polar}}
		\begin{proof}
			Let $G=(B^\top B)^{1/2}$. Then $B=UG$ is the polar decomposition and $G\succeq\delta I$. Since $G$ is symmetric and $U,V$ are orthogonal,
			\[
			\langle B,U-V\rangle_F
			=\tfrac12\operatorname{tr}\bigl(G(U-V)^\top(U-V)\bigr)
			\ge\tfrac{\delta}{2}\|U-V\|^2.
			\]
			By the optimality of $V$, we have $\langle B',U-V\rangle_F\le0$. The Cauchy--Schwarz inequality now gives
			\[
			\tfrac{\delta}{2}\|U-V\|^2\le\langle B-B',U-V\rangle_F\le\|B-B'\|\,\|U-V\|.
			\]
			This proves \eqref{eq:loc-polar}.
		\end{proof}
		\endgroup
		
		\begingroup
		\renewcommand{\proofname}{Proof of Lemma~\ref{lem:loc-align}}
		\begin{proof}
			When $\mu(X)>0$, the blockwise projection of $ZZ^\top X$ equals $ZP(Z^\top X)$. Applying Lemma~\ref{lem:loc-polar} with reference blocks $Z_iZ^\top X$ and using $\|\sigma WX\|\le \varepsilon_W\sqrt{3n}$, we obtain the first inequality in~\eqref{eq:loc-signal}.
			
			An optimal alignment maximizes $\operatorname{tr}(U^\top VQ)$ over $Q\in O(3)$. Write
			\[
			U^\top V=O_1\Sigma O_2^\top,\qquad \widetilde Q=O_2^\top QO_1 .
			\]
			Optimality gives $\operatorname{tr}(\Sigma \widetilde Q)=\operatorname{tr}\Sigma$. Since $\widetilde Q$ is orthogonal, each diagonal entry is at most one. Thus $\Sigma_{jj}>0$ forces $(\widetilde Q)_{jj}=1$, and all other entries in that row vanish. Hence $\Sigma \widetilde Q=\Sigma$. It follows that even when $U^\top V$ is singular, $U^\top VQ=O_1\Sigma O_1^\top\succeq0$. Combining this identity with $U^\top U=V^\top V=nI$ yields
			\begin{equation}\label{eq:loc-quadratic}
				U^\top\Delta=U^\top VQ-nI=-\tfrac12\Delta^\top\Delta .
			\end{equation}
			Taking $U=Z,V=X$ gives $Z^\top XQ=nI-\Delta^\top\Delta/2\succeq0$. Its smallest singular value is therefore at least $n-\|\Delta\|^2/2$, proving the second inequality in \eqref{eq:loc-signal}.
			
			For arbitrary $U,V$, choose $\widehat Z\in[Z]$ such that $\|\widehat Z-U\|=d(U,Z)$. By \eqref{eq:loc-quadratic},
			\[
			\|\widehat Z^\top\Delta\|
			\le\|(\widehat Z-U)^\top\Delta\|+\tfrac12\|\Delta^\top\Delta\|
			\le d(U,Z)\|\Delta\|+\tfrac12\|\Delta\|^2.
			\]
			Since $ZZ^\top=\widehat Z\widehat Z^\top$ and $\|\widehat Z\|_{\rm op}=\sqrt n$, this estimate controls the signal term. Adding the noise bound $\|\sigma W\Delta\|\le \varepsilon_W\|\Delta\|$ gives \eqref{eq:loc-aligned}.
		\end{proof}
		\endgroup
		
		\subsection{Spectral norm and leave-one-out noise bounds}\label{ap:noise}
		\begingroup
		\renewcommand{\proofname}{Proof of Lemma~\ref{lem:loc-noise}}
		\begin{proof}
			For any fixed unit vector $v\in\mathbb R^{3n}$, the quadratic form $v^\top Wv$ is centered Gaussian with variance
			\[
			2\sum_jv_j^4+4\sum_{j<k}v_j^2v_k^2
			=2\Bigl(\sum_j v_j^2\Bigr)^2=2.
			\]
			By the standard volume bound, the unit sphere admits a $1/4$-net $\mathcal N$ with $|\mathcal N|\le9^{3n}$. For unit vectors $v,u$ with $\|v-u\|\le1/4$, we have $|v^\top Wv-u^\top Wu|\le\|W\|_{\rm op}/2$. A union bound and the Gaussian tail estimate give
			\[
			\mathbb P\{\|W\|_{\rm op}>C_w\sqrt n\}
			\le \sum_{u\in\mathcal N}\mathbb P\{|u^\top Wu|> C_w\sqrt n/2\}
			\le 2\cdot9^{3n}e^{-C_w^2n/16}.
			\]
			
			For fixed indices $1\le i\le n$, $0\le t\le n$, and $1\le a,b\le3$, set
			\[
			Y=W_{i:}V^{t,i},\qquad r=3(i-1)+a .
			\]
			Conditional on $V^{t,i}$, $Y_{ab}=\sum_{k=1}^{3n} (W)_{rk}(V^{t,i})_{kb}$ is centered Gaussian by independence of the omitted block row and the leave-one-out iterate. The independent entries of row $r$ have variance two on the diagonal and one elsewhere, so the conditional variance is
			\[
			\operatorname{Var}(Y_{ab}\mid V^{t,i})
			=\sum_{k\ne r}((V^{t,i})_{kb})^2+2((V^{t,i})_{rb})^2
			=n+((V^{t,i})_{rb})^2\le n+1.
			\]
			The last equality and inequality follow from $(V^{t,i})^\top V^{t,i}=nI$ and $|(V^{t,i})_{rb}|\le1$, respectively. The Gaussian tail bound gives
			\[
			\mathbb P\!\left(
			|Y_{ab}|>\tfrac{C_1}{3}\sqrt{n\log n}\,\middle|\, V^{t,i}\right)
			\le 2n^{-C_1^2 n/[18(n+1)]}.
			\]
			Since $\|Y\|\le3\max_{a,b}|Y_{ab}|$, we obtain the second term in the probability bound by taking expectations and applying a union bound over the nine entries and the $n(n+1)$ pairs $(i,t)$. The claimed rate follows from $n^{-C_1^2n/[18(n+1)]}=n^{-(\nu+2)}n^{(\nu+2)/(n+1)}=O(n^{-(\nu+2)})$.
		\end{proof}
		\endgroup
		
		\subsection{A finite-step lower bound on block singular values}\label{ap:finite}
		\begingroup
		\renewcommand{\proofname}{Proof of Lemma~\ref{lem:loc-finite}}
		\begin{proof}
			We argue by induction, starting from $d_0^{(i)}=0$. Suppose that at some step $0\le t\le n$, every $i$ satisfies $d_t^{(i)}\le C_2\rho$. Fix $i$ and set $V=V^{t,i}$. Choose $Q\in O(3)$ to align $V$ optimally with $U^t$ and write
			\[
			\Delta=VQ-U^t,\qquad \|\Delta\|=d_t^{(i)}.
			\]
			The identity $W_{i:}U^t=W_{i:}VQ-W_{i:}\Delta$ and invariance of the Frobenius norm under right multiplication by $Q$ give
			\[
			\|W_{i:}U^t\|
			\le\|W_{i:}V^{t,i}\|+\|W\|_{\rm op}\|\Delta\|
			\le C_1\sqrt{n\log n}+C_w\sqrt n\,C_2\rho.
			\]
			Applying the singular value perturbation bound to $(AU^t)_i=Z_iZ^\top U^t+\sigma W_{i:}U^t$ and using \eqref{eq:loc-signal} and \eqref{eq:loc-tube} gives
			\begin{equation}\label{eq:loc-margin}
				\frac{\underline{s}_t^U}{n}\ge
				1-\frac{C_0^2\sigma^2}{2n}-C_1\rho
				-C_w C_2\,\frac{\sigma}{\sqrt n}\rho .
			\end{equation}
			Since $\sigma/\sqrt n\le c_{\rm loc}/\sqrt{\log n}$, the terms involving $\sigma^2/n$ and $\sigma\rho/\sqrt n$ sum to $o(1)$. Together with $C_1\rho<(1-\theta_+)/2$, this yields $\underline{s}_t^U\ge\theta_+ n$.
			
			For $t<n$, the aligned projection inputs differ by
			\[
			A^{(i)}VQ-AU^t=A\Delta-\sigma(W-W^{(i)})VQ .
			\]
			The decomposition $W-W^{(i)}=\Pi^{(i)}W+(I-\Pi^{(i)})W\Pi^{(i)}$ and the identity $\|\Pi^{(i)}V\|=\sqrt3$ give
			\[
			\|(W-W^{(i)})V\|\le \|W_{i:}V\|+\sqrt3\,\|W\|_{\rm op}
			\le C_1\sqrt{n\log n}+\sqrt3\,C_w\sqrt n.
			\]
			Each block of $V^{t+1,i}Q$ is a nearest orthogonal matrix to the corresponding block of $A^{(i)}VQ$. Since $\underline{s}_t^U\ge\theta_+ n$, we apply Lemma~\ref{lem:loc-polar} with reference blocks $(AU^t)_j$. Using~\eqref{eq:loc-aligned} and $\log n\ge1$, we obtain
			\[
			\begin{aligned}
				d_{t+1}^{(i)}
				&\le \frac{2}{\theta_+ n}\bigl(\|A\Delta\|+\sigma\|(W-W^{(i)})V\|\bigr)\\
				&\le \frac{2}{\theta_+}
				\left(\frac{C_0\sigma+d_t^{(i)}/2}{\sqrt n}+\frac{\varepsilon_W}{n}\right)d_t^{(i)}
				+C_3\rho ,
			\end{aligned}
			\]
			where \eqref{eq:loc-tube} ensures that $d_t^{(i)}\le2C_0\sigma$. The coefficient of $d_t^{(i)}$ on the right is therefore $o(1)$, which yields
			\[
			d_{t+1}^{(i)}\le\tfrac12d_t^{(i)}+C_3\rho\le C_2\rho.
			\]
			This proves the distance bound by induction for $t\le n$. By \eqref{eq:loc-margin}, the blockwise lower bound also holds up to and including $t=n$.
		\end{proof}
		\endgroup
		
		\subsection{Convergence of the auxiliary GPM sequence}\label{ap:fixed}
		\begingroup
		\renewcommand{\proofname}{Proof of Lemma~\ref{lem:loc-fixed}}
		\begin{proof}
			For $t\ge1$, denote the orbit distance between successive auxiliary GPM iterates by
			\[
			d_t=d(U^t,U^{t-1}).
			\]
			Suppose $\underline{s}_{t-1}^U\ge\theta_- n$ and set $U=U^{t-1}$. Choose $Q\in O(3)$ so that $\Delta=U^tQ-U$ satisfies $\|\Delta\|=d_t$. To compare $U^{t+1}Q$ with $U^t$, we use Lemma~\ref{lem:loc-polar} with reference blocks $(AU)_i$ and apply~\eqref{eq:loc-aligned}. This gives
			\begin{equation}\label{eq:loc-step}
				\begin{aligned}
					d_{t+1}
					&\le \|U^{t+1}Q-U^t\|\le \frac{2}{\theta_- n}\|A\Delta\|\\
					&\le \frac{2}{\theta_-}
					\left(\frac{C_0\sigma+d_t/2}{\sqrt n}+\frac{\varepsilon_W}{n}\right)d_t\le \tfrac12d_t .
				\end{aligned}
			\end{equation}
			The last inequality follows from $d_t\le2C_0\sigma$ and $\varepsilon_W/n\le C_w\sigma/\sqrt n=o(1)$.
			
			To bound $\|Q-I\|$, consider
			\[
			B=U^\top AU^t,\qquad B'=U^\top AU .
			\]
			Since $A$ is symmetric and $U^t=P(AU)$, we have
			\[
			B=(AU)^\top U^t
			=\sum_{i=1}^n\bigl((AU)_i^\top(AU)_i\bigr)^{1/2}
			\succeq\theta_- n^2 I .
			\]
			For the second matrix, $B'=(Z^\top U)^\top(Z^\top U)+\sigma U^\top WU$. It follows from \eqref{eq:loc-signal}, \eqref{eq:loc-tube}, and $\|U\|_{\rm op}=\sqrt n$ that
			\[
			B'\succeq\bigl[(n-C_0^2\sigma^2/2)^2-\varepsilon_W n\bigr]I\succeq\theta_- n^2 I .
			\]
			On $\mathcal E_{\rm loc}$, both eigenvalue estimates use only the lower bound on $\underline{s}_{t-1}^U$ and \eqref{eq:loc-tube}. In particular, they require no prior lower bound on $\underline{s}_t^U$. Since both matrices are positive definite, $P(BQ)=Q$ and $P(B')=I$. The identity $BQ-B'=U^\top A\Delta$, Lemma~\ref{lem:loc-polar}, and the estimates in \eqref{eq:loc-step} now give
			\[
			\sqrt n\,\|Q-I\|
			\le\frac{2\sqrt n}{\theta_- n^2}\|U^\top A\Delta\|
			\le\frac{2}{\theta_- n}\|A\Delta\|\le\tfrac12d_t .
			\]
			Since $(U^t)^\top U^t=nI$, we conclude that
			\begin{equation}\label{eq:loc-length}
				\|U^t-U^{t-1}\|\le d_t+\|U^t(I-Q)\|
				=d_t+\sqrt n\,\|I-Q\|\le\tfrac32d_t.
			\end{equation}
			
			We can now extend the blockwise bound by induction. Lemma~\ref{lem:loc-finite} gives $\underline{s}_j^U\ge\theta_+ n$ for $0\le j\le n$. Suppose that for some integer $\ell\ge n$ the weaker bound $\underline{s}_j^U\ge\theta_- n$ holds for $0\le j\le\ell$. Since \eqref{eq:loc-step} and \eqref{eq:loc-length} need only the blockwise bound at the preceding step, both estimates hold for $1\le t\le\ell+1$. Iterating the first gives $d_t\le2^{1-t}d_1$. Summing the resulting bounds on the step lengths yields
			\[
			\|U^{\ell+1}-U^n\|
			\le \tfrac32\sum_{t=n+1}^{\ell+1}2^{1-t}d_1
			\le 3\cdot2^{-n}d_1.
			\]
			Since $d_1\le2\sqrt{3n}$, the change in the input blocks satisfies
			\[
			\max_i\|(AU^{\ell+1})_i-(AU^n)_i\|
			\le 3(n+\varepsilon_W)2^{-n}d_1=o(n).
			\]
			The right-hand side is independent of $\ell$. For all sufficiently large $n$, it is less than $(\theta_+-\theta_-)n$. By the perturbation bound for the smallest singular value, $\underline{s}_n^U\ge\theta_+ n$ therefore implies $\underline{s}_{\ell+1}^U\ge\theta_- n$, completing the induction.
			
			Combining \eqref{eq:loc-length} with $d_t\le2^{1-t}d_1$ gives $\sum_{t\ge1}\|U^t-U^{t-1}\|<\infty$, so the iterates converge. Since $\mathcal X$ is closed and $\underline{s}$ and $d$ are continuous, the limit $S\in\mathcal X$ satisfies $\underline{s}(S)\ge\theta_- n$ and $d(S,Z)\le C_0\sigma$. Every block $(AS)_i$ is nonsingular. We can therefore use \eqref{eq:loc-polar} to pass to the limit in the update and obtain $\mathcal F(S)=S$.
		\end{proof}
		\endgroup
		
		
		\clearpage
		\begingroup
		\urlstyle{same}
		\hypersetup{pdfborder={0 0 0}}
		\pdfbookmark[1]{References}{paperreferences}
		
		\endgroup
		
	\end{document}